\documentclass[a4paper,fleqn]{cas-sc}

\usepackage[numbers,sort]{natbib}
\usepackage{algorithmic}
\usepackage{bbm}
\usepackage{eurosym}
\usepackage{latexsym}
\usepackage{upgreek}
\usepackage{mathtools}
\usepackage{mathdots}

\newtheorem{theorem}{Theorem}

\newtheorem{corollary}{Corollary}
\newtheorem{lemma}{Lemma}
\newtheorem{proposition}{Proposition}

\newtheorem{example}{Example}

\newtheorem{remark}{Remark}

\newcommand{\bfb}{\mbox{$\mbox{\boldmath $b$}$}} 
\newcommand{\bfc}{\mbox{$\mbox{\boldmath $c$}$}}

\newcommand{\bfe}{\mbox{$\mbox{\boldmath $e$}$}} 
\newcommand{\bff}{\mbox{$\mbox{\boldmath $f$}$}} 
\newcommand{\bfg}{\mbox{$\mbox{\boldmath $g$}$}} 
\newcommand{\bfh}{\mbox{$\mbox{\boldmath $h$}$}} 

\newcommand{\bfu}{\mbox{$\mbox{\boldmath $u$}$}} 
\newcommand{\bfv}{\mbox{$\mbox{\boldmath $v$}$}} 
\newcommand{\bfw}{\mbox{$\mbox{\boldmath $w$}$}} 
\newcommand{\bfx}{\mbox{$\mbox{\boldmath $x$}$}} 
\newcommand{\bfy}{\mbox{$\mbox{\boldmath $y$}$}} 

\newcommand{\sbfx}{\mbox{$\mbox{\boldmath \scriptsize $x$}$}} 
\newcommand{\sbfy}{\mbox{$\mbox{\boldmath \scriptsize $y$}$}} 

\newcommand{\bveps}{\mbox{$\mbox{\boldmath $\varepsilon$}$}} 

\newcommand{\bfzero}{\mbox{$\mbox{\boldmath $0$}$}} 

\newcommand{\bDelta}{\mbox{$\mbox{\boldmath $\Delta$}$}} 
\newcommand{\bnab}{\mbox{$\mbox{\boldmath $\nabla$}$}}

\newcommand{\bigzero}{\scalebox{0.9}{\mbox{\large $0$}}}

\date{}

\begin{document}

\shorttitle{The natural components of an autoregressive time series on Banach space}
\shortauthors{Phil Howlett and Brendan K. Beare}

\title[mode=title]{The natural components of an autoregressive time series on Banach space when the characteristic pencil has a countable spectral set accumulating at infinity}

\author[scg]{Phil Howlett}[orcid=0000-0003-2382-8137]
\cormark[1]
\author[se]{Brendan K. Beare}[orcid=0000-0001-9146-131X]

\address[scg]{{School of Mathematical Sciences, Adelaide University, Mawson Lakes Campus, SA, Australia. email:~phil.howlett@adelaide.edu.au.}}

\address[se]{School of Economics, University of Sydney, Camperdown, NSW, Australia. email:~brendan.beare@sydney.edu.au.}

\cortext[1]{Corresponding author}

\label{abs}
\begin{abstract}
We consider an autoregressive time series on Banach space where the spectral set for the characteristic linear pencil is a countably infinite collection of distinct nonzero points in the extended complex plane with a single accumulation point at infinity.  We assume the resolvent of the characteristic pencil is a bounded linear operator that is analytic everywhere except on the spectral set.  Subject to a strong convergence assumption on the ordered spectral projections we show that the time series can be represented as a countably infinite direct product of self-contained and self-determined components defined on separate subspaces by the spectral projections.  Each natural component for an isolated spectral point is represented as a forward, backward or outward flow that is uniquely fixed by an upstream boundary condition in the far distant past, the far distant future, or at a nominated initial time\textemdash depending on whether the corresponding spectral point is outside, inside, or on the unit circle.  The remnant component for the spectral point at infinity is a forward flow which requires a boundary value in the algebraic core of the propagating operator and a compatible backward orbit; the upstream flow defined by the backward orbit is unique if the propagating operator is injective on the algebraic core.
\end{abstract}


\maketitle

\section{Introduction}
\label{s:int}

Let $X, Y$ be Banach spaces and let $A_0, A_1 \in {\mathcal B}(X,Y)$ be nonzero bounded linear operators.  Consider the autoregressive equation of motion 
\begin{equation}
\label{int:e1}
A_0 \bfx_t + A_1 \bfx_{t-1} = \bveps_t 
\end{equation}
for all $t \in {\mathbb Z}$ where ${\mathbb Z} \coloneqq \{ 0, \pm1,\pm2,\pm3,\ldots \}$ and the time series $\bveps \coloneqq \{ \bveps_t \}_{t \in {\mathbb Z}} \in Y^{\mathbb Z}$ is known.  If $\bfx \coloneqq \{\bfx_t\}_{t \in {\mathbb Z}} \in X^{\mathbb Z}$ satisfies (\ref{int:e1}) we say that $\bfx$ is an $AR(1)$ autoregressive time series\footnote{Any $AR(n)$ autoregressive process can be reformulated as an $AR(1)$ autoregressive process.}  generated by the known innovation series $\bveps$.  The characteristic function $A:{\mathbb C} \rightarrow {\mathcal B}(X,Y)$ is a linear pencil on the complex plane ${\mathbb C}$ defined by $A(z) \coloneqq A_0 + zA_1$ for $z \in {\mathbb C}$.  Let ${\mathbb C}_{\infty} \coloneqq {\mathbb C} \cup \{ \infty\}$ denote the extended complex plane.  The spectral set for $A(z)$ is denoted by $\sigma = \sigma(A) \subset {\mathbb C}_{\infty}$.  If $\zeta \neq \infty$ and $A(\zeta)$ does not have a bounded inverse $A(\zeta)^{-1} \in {\mathcal B}(Y,X)$ then $\zeta \in \sigma$.  If $A_1$ does not have a bounded inverse $A_1^{-1} \in {\mathcal B}(Y,X)$ then $\infty \in \sigma$.  See \cite[Section IV.1, p 49]{goh1}.  Each $\zeta \in \sigma$ is called a spectral point for $A(z)$. 

\paragraph{\textbf{Assumptions}}   Let ${\mathbb N} = \{ 1,2,3,\ldots\}$ denote the set of natural numbers and write $s \pm {\mathbb N} = \{ s \pm n \mid n \in {\mathbb N} \}$ for each $s \in {\mathbb Z}$.  Let ${\mathbb N}_\infty = {\mathbb N} \cup \{ \infty\}$ denote the extended natural numbers.  We assume that (i) $\sigma \coloneqq \{ \zeta_n \}_{n \in {\mathbb N}_\infty} \subset {\mathbb C}_{\infty} \setminus \{ 0 \}$ is a countably infinite collection of points with $\zeta_m \neq \zeta_n$ when $m \neq n$ and $\zeta_n \to \zeta_\infty = \infty$ as $n \to \infty$; (ii) the resolvent $R(z) = A(z)^{-1} \in {\mathcal B}(Y,X)$ is analytic for all $z \in {\mathbb C}_\infty \setminus \sigma$; (iii) $R(z)$ can be represented by a Laurent series\footnote{The Laurent series representation at the spectral point $\zeta_n$ for $n \in {\mathbb N}$ is described in Section~\ref{s:nmb}.} in a deleted neighbourhood of each spectral point $\zeta_n$ for all $n \in {\mathbb N}$; and (iv) if $P_n \in {\mathcal B}(X)$ and $Q_n \in {\mathcal B}(Y)$ denote the spectral projections at $\zeta_n \in \sigma$ for each $n \in {\mathbb N}$ and ${\mathfrak P}_r \coloneqq \sum_{n=1}^r P_n \in {\mathcal B}(X)$ and ${\mathfrak Q}_r \coloneqq \sum_{n=1}^r Q_n \in {\mathcal B}(Y)$ then there exist projections ${\mathfrak P} = \mbox{{\bf s}\textendash lim}_{r \to \infty} {\mathfrak P}_r = \sum_{\mbox{\bf \scriptsize s}, n \in {\mathbb N}} P_n \in {\mathcal B}(X)$ and ${\mathfrak Q} = \mbox{{\bf s}\textendash lim}_{r \to \infty} {\mathfrak Q}_r = \sum_{\mbox{\bf \scriptsize s}, n \in {\mathbb N}} Q_n \in {\mathcal B}(Y)$ such that $\lVert {\mathfrak P}_r\bfx - {\mathfrak P}\bfx \rVert \to 0$ and $\lVert {\mathfrak Q}_r\bfy - {\mathfrak Q}\bfy \rVert \to 0$ as $r \to \infty$ for all $\bfx \in X$ and $\bfy \in Y$.  That is ${\mathfrak P}_r$ and ${\mathfrak Q}_r$ converge in the strong operator topology.  We write ${\mathfrak P}_r \stackrel{{\mbox{\bf \small s}}}{\longrightarrow} {\mathfrak P}$ and ${\mathfrak Q}_r \stackrel{{\mbox{\bf \small s}}}{\longrightarrow} {\mathfrak Q}$.  The symbol $\sum_{\mbox{\bf \scriptsize s}}$ will denote a summation that converges in the strong operator topology.  We also assume that
\begin{equation}
\label{int:e2}
\mbox{$\sum_{t \in {\mathbb Z}}$} \lVert \bveps_t \rVert r^{\lvert t \rvert} < \infty
\end{equation}
for all $r \in (0,1)$.  The inequality (\ref{int:e2}) implies that for each $\delta > 0$ we can find $T(\delta) \in {\mathbb N}$ such that $\lVert \bveps_t \rVert < e^{\delta \lvert t \rvert}$ for all $\lvert t \rvert \in T(\delta) + {\mathbb N}$.  If this condition is satisfied we say that $\bveps$ is subexponential.  An equivalent condition is that $\limsup_{p \to \pm \infty} \| \bveps_p \|^{1/|p|} \leq 1$.

\paragraph{\textbf{The direct product representation}}  If the projections ${\mathfrak P} \in {\mathcal B}(X)$ and ${\mathfrak Q} \in {\mathcal B}(Y)$ are well defined\footnote{If $X,Y$ are reflexive Banach spaces a sufficient condition is that the ordered sums ${\mathfrak P}_r = \sum_{n=1}^r P_n \in {\mathcal B}(X)$ and ${\mathfrak Q}_r = \sum_{n=1}^r Q_n \in {\mathcal B}(Y)$ converge in the weak operator topology as $r \to \infty$.  That is, for each $\bff \in X^*$ and $\bfg \in Y^*$, we have $\langle \bff, {\mathfrak P}_r \bfx \rangle \to \langle \bff, {\mathfrak P} \bfx \rangle$ and $\langle \bfg, {\mathfrak Q}_r \bfy \rangle \to \langle \bfg, {\mathfrak Q}\bfy \rangle$ as $r \to \infty$ for all $\bfx \in X$ and $\bfy \in Y$.  We write ${\mathfrak P}_r \stackrel{{\mbox{\bf \scriptsize w}}}{\longrightarrow} {\mathfrak P}$ and ${\mathfrak Q}_r \stackrel{{\mbox{\bf \scriptsize w}}}{\longrightarrow} {\mathfrak Q}$.  We refer readers to Section~\ref{s:rka} for a detailed discussion.} then we can define the \textit{remnant} spectral projections $P_\infty \coloneqq {\mathfrak P}^c = I_X - {\mathfrak P} \in{\mathcal B}(X)$ and $Q_\infty \coloneqq {\mathfrak Q}^c = I_Y - {\mathfrak Q} \in {\mathcal B}(Y)$.  The mutual annihilation properties $P_mP_n = \bigzero_X$ and $Q_mQ_n = \bigzero_Y$ for all $m,n \in {\mathbb N}_\infty$ with $m \neq n$ now allow us to define locally convex linear topological spaces ${\mathfrak X} = \mbox{$\prod_{n \in {\mathbb N}_\infty}$} X_n = \{ (\bfu_n)_{n \in {\mathbb N}_\infty} \mid \lVert \bfu_n \rVert_X < \infty\, \mbox{ for all } n \in {\mathbb N}_\infty \}$ and ${\mathfrak Y} = \mbox{$\prod_{n \in {\mathbb N}_\infty}$} Y_n = \{ (\bfv_n)_{n \in {\mathbb N}_\infty} \mid \lVert \bfv_n \rVert_Y < \infty \mbox{ for all } n \in {\mathbb N}_\infty \}$ where $\bfu_n = P_n \bfu \in P_nX = X_n$ and $\bfv_n = Q_n \bfv \in Q_n Y = Y_n$ for all $\bfu \in X$ and $\bfv \in Y$ and for all $n \in {\mathbb N}_\infty$.  The norms of individual components define countable collections of semi-norms $\rho_{n,X}(\bfu) = \lVert \bfu_n \rVert_X$ and $\rho_{n,Y}(\bfv) = \lVert \bfv_n \rVert_Y$ for each $n \in {\mathbb N}_\infty$ in the respective spaces ${\mathfrak X}$ and ${\mathfrak Y}$.  

\paragraph{\textbf{Contribution}}  {If $\bfx \in X^{\mathbb Z}$ is an $AR(1)$ time series generated by the innovation series $\bveps \in Y^{\mathbb Z}$ we show that for each $n \in {\mathbb N}_\infty$ the component $\bfx_n \in X_n^{\mathbb Z}$ is an $AR(1)$ time series generated by the component $\bveps_n \in Y_n^{\mathbb Z}$ of the innovation series.  If $\bfx_n \in X_n^{\mathbb Z}$ is an $AR(1)$ time series generated by the innovation series $\bveps_n \in Y_n^{\mathbb Z}$ for each $n \in {\mathbb N}_\infty$ it is always true that the time series $\bfx \coloneqq (\bfx_n)_{n \in {\mathbb N}_\infty} \in {\mathfrak X}^{\mathbb Z}$ is generated by the innovation series $\bveps \coloneqq (\bveps_n)_{n \in {\mathbb N}_\infty} \in {\mathfrak Y}^{\mathbb Z}$.   In this case we prove that the ordered sums $\bfx = \sum_{n \in {\mathbb N}_\infty} \bfx_n \in X^{\mathbb Z}$ and $\bveps = \sum_{n \in {\mathbb N}_\infty} \bveps_n \in Y^{\mathbb Z}$ are well defined if and only if $\sum_{n \in {\mathbb N}_\infty} \bfx_{n,t} \coloneqq \lim_{r \to \infty} \sum_{n=1}^r \bfx_{n,t} + \bfx_{\infty,t}$ converges in $X$ for all $t \in {\mathbb Z}$.  If so then it is also true that $\sum_{n \in {\mathbb N}_\infty} \bveps_{n,t} \coloneqq \lim_{r \to \infty} \sum_{n=1}^r \bveps_{n,t} + \bveps_{\infty,t}$ converges in $Y$ for all $t \in {\mathbb Z}$.  We can now say that $\bfx \in X^{\mathbb Z}$ is generated by $\bveps \in Y^{\mathbb Z}$.}

The essence of our contribution is that we find explicit solutions for each component.  If $\bfx \in X^{\mathbb Z}$ and $\bveps \in Y^{\mathbb Z}$ satisfy (\ref{int:e1}) for all $t \in {\mathbb Z}$ then for each $n \in {\mathbb N}_\infty$ we begin by showing that $\bfx_n \in X_n^{\mathbb Z}$ and $\bveps_n \in Y_n^{\mathbb Z}$ satisfy the projected equation
\begin{equation}
\label{int:e3}
A_0 \bfx_{n,t} + A_1 \bfx_{n, t-1} = \bveps_{n, t} 
\end{equation}
for all $t \in {\mathbb Z}$.  Thus each $\bfx_n$ is an $AR(1)$ time series solution to (\ref{int:e3}) generated by $\bveps_n$ and the pairs $(\bfx_n, \bveps_n ) \in X_n^{\mathbb Z} \times Y_n^{\mathbb Z}$ are self-contained and self-determined.  The component $\bfx_n$ is represented as a forward flow if $\lvert \zeta_n \rvert > 1$, as a backward flow if $\lvert \zeta_n \rvert < 1$ and as an outward flow if $\lvert \zeta_n \rvert = 1$.  We find an explicit solution to (\ref{int:e3}) and show that $\bfx_n$ is the sum of two parts\textemdash a particular  cumulation series $(\bfx_P)_n$ depending only on $\bveps_n$ and a complementary series $(\bfx_C)_n$ determined by an arbitrary boundary constant.  When $\zeta_n \neq \infty \Leftrightarrow n \in {\mathbb N}$ the constant lies in the projected subspace $X_n$ and the flow is uniquely defined.  When $\zeta_\infty = \infty \Leftrightarrow n = \infty$ the constant must lie in the algebraic core ${\mathcal C}_{G_\infty}(X_\infty) \subset X_\infty$ of the quasinilpotent propagating operator $G_\infty$, in order to define a compatible upstream branch for the prescribed downstream forward flow.  The upstream branch is uniquely defined by the boundary constant if the propagating operator is injective on the algebraic core.  The propagating operator and algebraic core are defined in Sections~\ref{s:nmb} and \ref{s:ft} respectively.  The complementary series is the general solution when $\bveps_n = \{\bfzero\}_{t \in {\mathbb Z}}$ for all $n \in {\mathbb N}_\infty$.

The collection of all explicit solutions for the components $\bfx_n \in X_n^{\mathbb Z}$ defines an explicit solution for a componentwise reconstructed time series $\bfx = (\bfx_n)_{n \in {\mathbb N}_\infty} \in {\mathfrak X}^{\mathbb Z}$ generated by the corresponding componentwise reconstructed innovation series $\bveps = (\bveps_n)_{n \in {\mathbb N}_\infty} \in {\mathfrak Y}^{\mathbb Z}$.  The more demanding conclusion that $\bfx \in X^{\mathbb Z}$ and $\bveps \in Y^{\mathbb Z}$ requires convergence of the respective ordered sums $\sum_{n \in {\mathbb N}_\infty} \bfx_{n,t} \in X$ and $\sum_{n \in {\mathbb N}_\infty} \bveps_{n,t} \in Y$ for all $t \in {\mathbb Z}$.  A precise statement is given in Proposition~\ref{nmb:prop1}.

\paragraph{\textbf{Application to random series}}  The series $\bveps = \{ \bveps_t \}_{t \in {\mathbb Z}}$ can be regarded as a \textit{realization} of a \textit{random} time series.  Let $(\Omega, \Sigma,\mu)$ be a probability space.  For each $t \in {\mathbb Z}$ let $\bveps_t: \Omega \to Y$ be a $\mu$-measurable function.  Choose $r \in (0,1)$.  If ${\mathbb E}[ \sum_{t \in {\mathbb Z}} \lVert \bveps_t \rVert r^{\lvert t \rvert} ] = \sum_{t \in {\mathbb Z}} {\mathbb E}[ \lVert \bveps_t \rVert ] r^{\lvert t \rvert} < \infty$ then $\sum_{t \in {\mathbb Z}} \lVert \bveps_t(\omega) \rVert r^{\lvert t \rvert} < \infty$ almost surely.  Apply the preceding argument to a countable sequence $\{ r_n \} \subset (0,1)$ with $r_n \uparrow 1$ as $n \uparrow \infty$ and intersect the resulting probability one events. Finiteness for all $r \in (0,1)$ follows by choosing $n$ with $r<r_n$.  Now suppose $\omega \in \Omega$ is fixed \textit{a priori}.  In this case the solution to $A_0 \bfx_t(\omega) + A_1 \bfx_{t-1}(\omega) = \bveps_t(\omega)$ for all $t \in {\mathbb Z}$ is a \textit{realized} time series $\bfx = \bfx(\omega)$ generated by a \textit{realized} subexponential series $\bveps = \bveps(\omega)$.  Thus our results apply almost surely to $(\bfx(\omega), \bveps(\omega))$.

\section{Relationship to previous research and significance of the new results}
\label{s:rpr}

The representation of cointegrated autoregressive time series is of particular interest to statisticians and economists.  See \cite{bea1,bea2,how1,sch1} for recent reviews of the literature.

\paragraph{\textbf{The Granger-Johansen Representation Theorem}}  If $A_0, A_1 \in {\mathcal B}({\mathbb C}^m)$ are matrices and $\det A(z) \neq 0$ for $\lvert z \rvert \leq 1$ the autoregressive time series $\bfx$ can be modelled as a stable forward flow.  If $\det A(z) \neq 0$ for $\lvert z \rvert \leq 1$ and $z \neq 1$ but $\det A(1) = 0$ then $\bfx$ is called a \textit{unit root} process and the forward flow is no longer stable.  The Granger\textendash Johansen Representation Theorem (GJRT) for unit root processes on finite-dimensional Euclidean space was proposed by Engle and Granger \cite{eng1} in 1987 and later proved in modified form by Johansen \cite{joh1,joh2}.  The GJRT has since been extended to Hilbert space \cite{bea2,fra1} subject to certain practical but nevertheless mathematically restrictive assumptions.  In 2024 the GJRT was extended to all unit root processes on Banach space by Howlett et al.~\cite{how1}.   They showed that each $\bfx \in X^{\mathbb Z}$ can be expressed as the sum $\bfx = \bfx_{\mbox{\scriptsize sin}} + \bfx_{\mbox{\scriptsize reg}}$ of a singular pure unit root process $\bfx_{\mbox{\scriptsize sin}} \in P_1(X)^{\mathbb Z} = X_1^{\mathbb Z}$ and a regular stable time series $\bfx_{\mbox{\scriptsize reg}} \in P_1^c(X)^{\mathbb Z} = [X_1^c]^{\mathbb Z}$ on complementary subspaces defined by the spectral projections at $\zeta = 1 \in \sigma$.  This representation could also be expressed in the form $\bfx \cong (\bfx_{\mbox{\scriptsize sin}}, \bfx_{\mbox{\scriptsize reg}}) \in X_1^{\mathbb Z} \times [X_1^c]^{\mathbb Z}$.  

\paragraph{\textbf{A finite set of natural components}}  The paper \cite{how2} considered an autoregressive time series on Banach space where the spectral set $\sigma \subset {\mathbb C}_\infty$ consists entirely of a finite collection of distinct points.  The paper extended the results in \cite{how1} to find a finite-component spectral  representation $\bfx \cong (\bfx_\zeta)_{\zeta \in \sigma} \in \prod_{\zeta \in \sigma} X_\zeta^{\mathbb Z}$.  See also \cite{bea2} for a similar decomposition on ${\mathbb C}^m$.  The direct product notation used in \cite{how2} emphasizes the separate self-determined and self-contained evolution of the different components.  

\paragraph{\textbf{A countably infinite set of natural components}}  We extend the results in \cite{how2} by allowing the spectral set to consist entirely of a countably infinite collection of distinct points $\{ \zeta_n \}_{n \in {\mathbb N}_\infty} \subset {\mathbb C}_\infty \setminus \{0\}$ with $\zeta_n \to \zeta_\infty = \infty$ as $n \to \infty$.  Each $\zeta_n \neq \infty \Leftrightarrow n \in {\mathbb N}$ is an isolated singularity of $R(z)$ but the singularity at $\zeta_\infty = \infty$ is not isolated.  The key idea is to define a \textit{remnant} resolvent by setting $R_\infty(z) = R(z) -  \sum_{{\bf s},n \in {\mathbb N}} R_{n, \mbox{\scriptsize\textup{sg}}}(z)$ for all $z \notin \sigma$ and $R_\infty(\zeta_n) = P_\infty R_{n, \mbox{\scriptsize\textup{rg}}}(\zeta_n)Q_\infty$ for all $n \in {\mathbb N}$.  It follows that the remnant resolvent is analytic for all $z \in {\mathbb C}$.  Thus $R_\infty(z) = \sum_{\ell \in {-1+{\mathbb N}}} z^\ell R_{\infty,\ell}$ contains only nonnegative powers.  If $R_{\infty,\ell} \neq 0$ for some $\ell \in {\mathbb N}$ we say $R_\infty(z)$ has an isolated singularity at $\zeta_\infty = \infty$.  In any case we write $R_\infty(z) = R_{\infty, \mbox{\scriptsize\textup{sg}}}(z)$ so that $R(z) = \sum_{{\bf s},n \in {\mathbb N}_\infty} R_{n, \mbox{\scriptsize\textup{sg}}}(z)$ for all $z \notin \sigma$. 

\paragraph{\textbf{Significance of the new results}}  The decomposition of a time series into self-contained and self-determined components will simplify observation and analysis of the series.  It should  be possible to isolate individual key components by projecting the observed data onto the relevant subspaces.  The extension to countably infinite spectral sets with a single accumulation point at infinity allows us to consider the important practical case of an autoregressive series where $A_0 = I \in {\mathcal B}(X)$ is the identity and $A_1 \in {\mathcal B}(X)$ is compact\textemdash provided assumption (iv) is satisfied.  In this case the spaces $X_n$ for $n \neq \infty$ must be finite-dimensional but the space $X_\infty$ may be infinite-dimensional.

\section{Notation and mathematical background}
\label{s:nmb}

For each $\zeta_n \neq \infty$ write $A(z) = A_{n,0} + (z-\zeta_n) A_1$ where $A_{n,0} \coloneqq A_0 + \zeta_n A_1$ and for each interval $J \subset [0, \infty]$ let ${\mathcal D}_{n, J} = \{ z \in {\mathbb C} \mid \lvert z - \zeta_n \rvert \in J \}$.  The Laurent series results are adapted from \cite{alb1,alb2}.  See also \cite{goh1, seo1, stu1}.  The natural components corresponding to the isolated singularities of the resolvent when the spectral set is finite are defined and described in \cite{how2}.  The remnant projections and the associated remnant resolvent are new.  A singularity at infinity of the remnant resolvent must be an isolated singularity so we can mimic the methodology in \cite{how2} to define the remnant natural components.    

\paragraph{\textbf{The Laurent series representation for \boldmath $R(z)$ at $\zeta_n \neq \infty$}}  Let $\zeta_n \in \sigma \subset {\mathbb C}$ with $\zeta_n \neq 0$ and let $r \in (0, \infty]$.  The resolvent $R(z)$ is analytic for $z \in {\mathcal D}_{n, (0,r)} = \{z \in {\mathbb C} \mid \lvert z - \zeta_n \rvert \in (0,r)\}$ and can be represented in the form
\begin{equation}
\label{nmb:e1}
R(z) = \mbox{$\sum_{k \in {\mathbb N}}$} (z - \zeta_n)^{-k}R_{n,-k} + \mbox{$\sum_{\ell \in -1+{\mathbb N}}$} (z - \zeta_n)^{\ell}R_{n,\ell} = R_{n, \mbox{\scriptsize\textup{sg}}}(z) + R_{n, \mbox{\scriptsize\textup{rg}}}(z)  
\end{equation}
if and only if $\{ R_{n,j}\}_{j \in {\mathbb Z}} \subset {\mathcal B}(Y,X)$ satisfy the magnitude constraints $\lim_{k \to \infty} \lVert R_{n,-k} \rVert^{1/k} = 0$ and $\lim_{\ell \to \infty} \lVert R_{n,\ell} \rVert^{1/\ell} \leq 1/r$ and the systems of left and right fundamental equations
\begin{equation}
\label{nmb:e2}
R_{n,j-1}A_1 + R_{n,j}A_{n,0} = \delta_{0,j} I_X \mbox{ and }  A_1R_{n,j-1} + A_{n,0}R_{n,j} = \delta_{0,j} I_Y 
\end{equation}
where $\delta_{0,j} = 1$ if $j=0$ and $\delta_{0,j} = 0$ if $j \in {\mathbb Z} \setminus \{0\}$.  If these conditions are  satisfied then

\begin{enumerate}[(i)]
\item the singular part is $R_{n, \mbox{\scriptsize\textup{sg}}}(z) = [ R_{n,-1}A_{n,0} + (z - \zeta_n) I_X]^{-1}R_{n,-1}$ for $z \in {\mathcal D}_{n, (0, \infty)}$;
\item the regular part is $R_{n, \mbox{\scriptsize\textup{rg}}}(z) = [I_X + (z - \zeta_n) R_{n,0}A_1 ]^{-1}R_{n,0}$ for $z \in {\mathcal D}_{n, [0,r)}$;
\item $R_{n,-k} = (-1)^{k-1}(R_{n,-1}A_{n,0})^{k-1}R_{n,-1}$ for $k \in {\mathbb N}$;
\item $R_{n,\ell} = (-1)^{\ell}(R_{n,0}A_1)^{\ell}R_{n,0}$ for $\ell \in -1+{\mathbb N}$;
\item the spectral projections at $\zeta_n$ are $P_n = R_{n,-1}A_1, P_n^c = I_X - P_n = R_{n,0}A_{n,0} \in {\mathcal B}(X)$ and $Q_n = A_1 R_{n,-1}, Q_n^c = I_Y - Q_n = A_{n,0}R_{n,0} \in {\mathcal B}(Y)$;
\item the spectral projections separate $R_{n, \mbox{\scriptsize\textup{sg}}}(z)$ and $R_{n, \mbox{\scriptsize\textup{rg}}}(z)$ with $R_{n,-k} = P_n R_{n,-k}Q_n$ for $k \in {\mathbb N}$ and $R_{n, \ell} = P_n^c R_{n,\ell} Q_n^c$ for $\ell \in -1+{\mathbb N}$; and
\item $A_i = Q_n A_i P_n + Q_n^c A_i P_n^c$ for each $i=0,1$.
\end{enumerate}
Note that $R_{n,-1} \neq \bigzero$ if and only if $R(z)$ has an isolated singularity at $z = \zeta_n$.

\paragraph{\textbf{The projected time series for \boldmath $\zeta_n \neq \infty$}}  The resolvent $R(z)$ has an isolated singularity at $z = \zeta_n$ and the Laurent series representation shows that $A_0 = Q_nA_0P_n + Q_n^cA_0P_n^c$.  It follows that $Q_nA_0 = A_0P_n = Q_nA_0P_n$.  We also have $Q_nA_1 = A_1R_{n,-1}A_1 = A_1P_n$.  If we multiply (\ref{int:e1}) on the left by $Q_n$ and use the previous identities we obtain the projected autoregressive equation of motion (\ref{int:e3}) for the case $n \in {\mathbb N}$.  However there is another form of the projected equation which gives more insight into the evolution of the time series.  Define the operator $H_n \coloneqq \zeta_n I_X - R_{n,-1}A_{n,0} \in {\mathcal B}(X)$.  The operator $(R_{n,-1}A_{n,0}) \in {\mathcal B}(X)$ is quasinilpotent with $\lVert (R_{n,-1}A_{n,0})^p \rVert^{1/p} \to 0$ as $p \to \infty$.  Now the Neumann expansion shows that
\begin{equation}
\label{nmb:e3}
H_n^{-1} = \mbox{$\sum_{k \in {\mathbb N}}$}\, \zeta_n^{-k}(R_{n,-1}A_{n,0})^{k-1} 
\end{equation}
is well defined.  The properties of the Laurent series coefficients  show that
\begin{align}
\label{nmb:e4}
{H_n}^{-1}R_{n,-1}A_0 & = [ \mbox{$\sum_{k \in {\mathbb N}}$}\, \zeta_n^{-k}(R_{n,-1}A_{n,0})^{k-1} ]R_{n,-1}[A_{n,0} - \zeta_n  A_1] \nonumber \\
& = - R_{n,-1}A_1 + \mbox{$\sum_{k \in {\mathbb N}}$}\, \zeta_n^{-k} [ (R_{n,-1}A_{n,0})^{k-1} R_{n,-1}A_{n,0} - (R_{n,-1}A_{n,0})^kR_{n,-1}A_1 ] \nonumber \\
& = - P_n + \mbox{$\sum_{k \in {\mathbb N}}$}\, \zeta_n^{-k} (-1)^{k-1} [ R_{n,-k}A_{n,0} + R_{n,-k-1} A_1 ] \nonumber \\
& = -P_n
\end{align}
where we have used the identity $R_{n,-k}A_{n,0} + R_{n,-k-1} A_1 = \bigzero$ for all $k \in {\mathbb N}$.  Note that $H_nP_n = (\zeta_n I_X - R_{n,-1}[A_0 + \zeta_nA_1])P_n = \zeta_n P_n - R_{n,-1}Q_n[A_0 + \zeta_nA_1] = \zeta_n P_n - P_n R_{n,-1}A_{n,0} = P_n(\zeta_nI_X - R_{n,-1}A_{n,0}) = P_nH_n$.  Therefore $P_n = H_n^{-1}P_nH_n = H_nP_nH_n^{-1}$ and hence $H_n^{-1}P_n = H_n^{-1}(H_nP_nH_n^{-1}) = P_nH_n^{-1}$.  It follows that $H_n:X_n \to X_n$ and $H_n^{-1}:X_n \to X_n$.  If we multiply (\ref{int:e1}) on the left by $H_n^{-1}R_{n,-1}$ and use (\ref{nmb:e4}) we obtain the forward recursion
\begin{equation}
\label{nmb:e5}
\bfx_{n,t} = (-1) H_n^{-1}R_{n,-1}\bveps_{n,t} + H_n^{-1} \bfx_{n,t-1} \in X_n
\end{equation}
for all $t \in {\mathbb Z}$.  We call $H_n^{-1}$ the propagating operator for (\ref{nmb:e5}).  Multiplying through by $H_n$ and replacing $t$ by $t+1$ we obtain the backward recursion
\begin{equation}
\label{nmb:e6}
\bfx_{n,t} = R_{n,-1}\bveps_{n,t+1} + H_n \bfx_{n,t+1} \in X_n
\end{equation}
for all $t \in {\mathbb Z}$.  We call $H_n$ the propagating operator for (\ref{nmb:e6}). 

\paragraph{\textbf{The projected time series for \boldmath $\zeta_\infty = \infty$}}  The resolvent is necessarily singular at $\zeta_\infty = \infty$ because there is no neighbourhood of infinity on which $R(z)$ is analytic.  Thus infinity is not an isolated singularity of $R(z)$.  We will show that the \textit{remnant} resolvent     
\begin{equation}
\label{nmb:e7}
R_\infty(z) \coloneqq \left\{ \begin{array}{ll}
R(z) - \mbox{$\sum_{{\bf s},n \in {\mathbb N}}$} R_{n, \mbox{\scriptsize\textup{sg}}}(z) & \mbox{ for } z \notin \sigma \\
P_\infty R_{n, \mbox{\scriptsize\textup{rg}}}(\zeta_n)Q_\infty & \mbox{ if } z = \zeta_n \mbox{ for each } n \in {\mathbb N} \end{array} \right. 
\end{equation}
is analytic for all $z \in {\mathbb C}$.  Thus a singularity of $R_\infty(z)$ at infinity is necessarily an {isolated singularity\footnote{If $\sigma = \{ \zeta_n\}_{n \in {\mathbb N}_\infty}$ is countably infinite and $\zeta_n \to \zeta_\infty = \infty$ as $n \to \infty$ then the remnant resolvent $R_\infty(z)$ is well defined provided ${\mathfrak P}_r \stackrel{\mbox{\bf \scriptsize s}}{\longrightarrow} {\mathfrak P}$ and ${\mathfrak Q}_r \stackrel{\mbox{\bf \scriptsize s}}{\longrightarrow} {\mathfrak Q}$ as $r \to \infty$.  If $\sigma = \{ \zeta_n \}_{n=1}^r \cup \{ \infty\}$ for some $r \in {\mathbb N}$ is finite the remnant resolvent is always well defined.}.}  It follows that the remnant resolvent can be represented by a Maclaurin series $R_\infty(z) = \sum_{\ell \in -1+{\mathbb N}} z^{\ell}R_{\infty,\ell}$ for all $z \in {\mathbb C}$.  In Section~\ref{s:mr} we will show that
\begin{equation}
\label{nmb:e8}
R_{\infty,\ell} = (-1)^{\ell}(R_{\infty,0}A_1)^{\ell}R_{\infty,0} \in {\mathcal B}(Y,X)
\end{equation}
for all $\ell \in -1+{\mathbb N}$ where $R_{\infty,0} = P_\infty A_0^{-1} = A_0^{-1}Q_\infty = P_\infty A_0^{-1}Q_\infty \in {\mathcal B}(Y,X)$ is defined directly in terms of the \textit{remnant} projections $P_\infty = {\mathfrak P}^c \in {\mathcal B}(X)$ and $Q_\infty = {\mathfrak Q}^c \in {\mathcal B}(Y)$.   We have  $Q_\infty A_i = A_i - \sum_{\mbox{\bf \scriptsize s}, n \in {\mathbb N}} Q_nA_i = A_i - \sum_{\mbox{\bf \scriptsize s}, n \in {\mathbb N}} A_iP_n = A_iP_\infty$ for each $i=0,1$.  If we multiply (\ref{int:e1}) on the left by $Q_\infty$ and use the previous identities we obtain the projected autoregressive equation of motion (\ref{int:e3}) for the case $n=\infty$.  Once again  there is another form of the projected equation which gives more insight into the evolution of the time series.  The operator $G_\infty \coloneqq R_{\infty,0}A_1 \in {\mathcal B}(X)$ is quasinilpotent with $\lVert G_\infty^p \rVert^{1/p} \to 0$ as $p \to \infty$.   Thus $G_\infty$ is not invertible.  We note that $G_\infty P_\infty = (R_{\infty,0}A_1)P_\infty = R_{\infty,0}(A_1P_\infty) = R_{\infty,0}(Q_\infty A_1) = R_{\infty,0}(A_0R_{\infty,0})A_1 = (R_{\infty,0}A_0)(R_{\infty,0}A_1) = P_\infty G_\infty$ and $G_\infty P_\infty^c = G_\infty(I_X - P_\infty)=G_\infty - G_\infty P_\infty = G_\infty - P_\infty G_\infty = (I_X - P_\infty)G_\infty = P_\infty^cG_\infty$.   Therefore $G_\infty: X_\infty \to X_\infty$ and $G_\infty:X_\infty^c \to X_\infty^c$.   If we multiply (\ref{int:e1}) on the left by $R_{\infty,0} = P_\infty A_0^{-1}$ and use the identity $R_{\infty,0} = R_{\infty,0}Q_\infty$ we can rearrange the terms to obtain the forward recursion
\begin{equation}
\label{nmb:e9}
\bfx_{\infty,t} = R_{\infty,0}\bveps_{\infty,t} - G_\infty \bfx_{\infty,t-1} \in X_\infty
\end{equation}
for all $t \in {\mathbb Z}$.  We call $G_\infty$ the \textit{remnant} propagating operator for (\ref{nmb:e9}).

\paragraph{\textbf{The time series reconstruction problem}} If ${\mathfrak P} = \mbox{{\bf s}\textendash lim}_{r \to \infty} {\mathfrak P}_r = \sum_{\mbox{\bf \scriptsize s}, n \in {\mathbb N}} P_n$ and ${\mathfrak Q} = \mbox{{\bf s}\textendash lim}_{r \to \infty} {\mathfrak Q}_r = \sum_{\mbox{\bf \scriptsize s}, n \in {\mathbb N}} Q_n$ are well defined projections then the remnant projections $P_\infty = {\mathfrak P}^c$ and $Q_\infty = {\mathfrak Q}^c$ satisfy the key identities $\mbox{{\bf s}\textendash lim}_{r \to \infty}\sum_{n=1}^r P_n + P_\infty = I_X$ and $\mbox{{\bf s}\textendash lim}_{r \to \infty}\sum_{n=1}^r Q_n + Q_\infty = I_Y$.  Let $\bfx_n \in X_n^{\mathbb Z}$ denote the component of the time series generated by the component $\bveps_n \in Y_n^{\mathbb Z}$ of the innovation series for each $n \in {\mathbb N}_\infty$.  If we define $\bfx \coloneqq ( \bfx_n )_{n \in {\mathbb N}_\infty} \in {\mathfrak X}^{\mathbb Z}$ and $\bveps \coloneqq (\bveps_n)_{n \in {\mathbb N}_\infty} \in {\mathfrak Y}^{\mathbb Z}$ then we will say that the reconstructed time series $\bfx \in {\mathfrak X}^{\mathbb Z}$ is generated by the reconstructed innovation series $\bveps \in {\mathfrak Y}^{\mathbb Z}$.  Proposition~\ref{nmb:prop1} gives necessary and sufficient conditions to ensure the stronger conclusion that $\bfx = \sum_{n \in {\mathbb N}_\infty} \bfx_n \in X^{\mathbb Z}$ and $\bveps = \sum_{n \in {\mathbb N}_\infty} \bveps_n\in Y^{\mathbb Z}$.  In this case we shall refer to the reconstruction as an ordered norm-convergent reconstruction.

\begin{proposition}
\label{nmb:prop1}
Let $\bfx_n \in X_n^{\mathbb Z}$ be the time series generated by the known innovation series $\bveps_n \in Y_n^{\mathbb Z}$ for each $n \in {\mathbb N}_\infty$ and define $\bfx \coloneqq ( \bfx_n )_{n \in {\mathbb N}_\infty} \in {\mathfrak X}^{\mathbb Z}$ and $\bveps = ( \bveps_n )_{n \in {\mathbb N}_\infty} \in {\mathfrak Y}^{\mathbb Z}$.  The time series $\bfx \in X^{\mathbb Z}$ and the innovation series $\bveps \in Y^{\mathbb Z}$ if and only if $\sum_{n \in {\mathbb N}_\infty} \bfx_{n,t} \in X$ for all $t \in {\mathbb Z}$.  If so then $\bfx_t = \sum_{n \in {\mathbb N}_\infty} \bfx_{n,t} \in X$ and $\bveps_t = \sum_{n \in {\mathbb N}_\infty} \bveps_{n,t} \in Y$ for all $t \in {\mathbb Z}$ with $P_m \bfx_t = \bfx_{m,t}$ and $Q_m \bveps_t = \bveps_{m,t}$ for each $m \in {\mathbb N}_\infty$ and all $t \in {\mathbb Z}$.  We will say that $\bfx = \sum_{n \in {\mathbb N}_\infty} \bfx_n \in X^{\mathbb Z}$ and that $\bveps = \sum_{n \in {\mathbb N}_\infty} \bveps_n \in Y^{\mathbb Z}$.
\end{proposition}  

\textbf{Proof.}  Suppose $\bfx \in X^{\mathbb Z}$ and $\bveps \in Y^{\mathbb Z}$ satisfy (\ref{int:e1}).  Therefore  $Q_nA_0 \bfx_t + Q_nA_1 \bfx_{t-1} = Q_n\bveps_t$ for each $n \in {\mathbb N}_\infty$ and all $t \in {\mathbb Z}$.  It follows from the identities $Q_nA_i = A_iP_n$ for each $i=0,1$ that $A_0P_n \bfx_t + A_1P_n \bfx_{t-1} = Q_n\bveps_t$ for all $t \in {\mathbb Z}$.  This shows that $\bfx_n = P_n \bfx \in X_n^{\mathbb Z}$ and $\bveps_n = Q_n \bveps \in Y_n^{\mathbb Z}$ satisfy (\ref{int:e3}) for all $n \in {\mathbb N}_\infty$.  Now $I_X = \sum_{\mbox{\bf \scriptsize s}, n \in {\mathbb N}_\infty} P_n \Rightarrow \bfx_t = \sum_{n \in {\mathbb N}_\infty} P_n\bfx_t = \sum_{n \in {\mathbb N}_\infty} \bfx_{n,t}$ for all $t \in {\mathbb Z}$.  Therefore $\sum_{n \in {\mathbb N}_\infty} \bfx_{n,t}$ converges in $X$ for all $t \in {\mathbb Z}$.

Suppose $\bfx_n \in X_n^{\mathbb Z}$ and $\bveps_n \in Y_n^{\mathbb Z}$ satisfy (\ref{int:e3}) for all $n \in {\mathbb N}_\infty$ and $\sum_{n \in {\mathbb N}_\infty} \bfx_{n,t} \in X$ for all $t \in {\mathbb Z}$.  Then $\lVert \sum_{n=r+1}^s \bfx_{n,t} \rVert_X \to 0$ as $r,s \to \infty$.  Choose $M > 0$ so that $\lVert A_i \bfx \rVert_Y \leq M \lVert \bfx \rVert_X$ for each $i=0,1$ and all $\bfx \in X$.  Thus $\lVert \sum_{n=r+1}^s \bveps_{n,t} \rVert_Y \leq M \lVert \sum_{n = r+1}^s \bfx_{n,t} \rVert_X + M \lVert \sum_{n = r+1}^s \bfx_{n,t-1} \rVert_X \to 0$ as $r,s \to \infty$ so $\sum_{n \in {\mathbb N}_\infty} \bveps_{n,t} \in Y$ for all $t \in {\mathbb Z}$.  Therefore
\begin{equation*}
A_0 \mbox{$\sum_{n \in {\mathbb N}_\infty}$} \bfx_{n,t} + A_1 \mbox{$\sum_{n \in {\mathbb N}_\infty}$} \bfx_{n,t-1} = \mbox{$\sum_{n \in {\mathbb N}_\infty}$} \left[ A_0 \bfx_{n,t} + A_1 \bfx_{n,t-1} \right] = \mbox{$\sum_{n \in {\mathbb N}_\infty}$} \bveps_{n,t}
\end{equation*}
for all $t \in {\mathbb Z}$.  If we define $\bfx_t = \sum_{n \in {\mathbb N}_\infty} \bfx_{n,t} \in X$ and $\bveps_t = \sum_{n \in {\mathbb N}_\infty} \bveps_{n,t} \in Y$ for all $t \in {\mathbb Z}$ then $P_m \bfx_t = \bfx_{m,t}$ and $Q_m \bveps_t = \bveps_{m,t}$ for each $m \in {\mathbb N}_\infty$ and $A_0 \bfx_t + A_1 \bfx_{t-1} = \bveps_t$ for all $t \in {\mathbb Z}$.  Thus we have shown that $\bfx \in X^{\mathbb Z}$ and $\bveps \in Y^{\mathbb Z}$ satisfy (\ref{int:e1}).  $\hfill \Box$

\textbf{The weighted difference operators}. For each $\bveps \in Y^{\mathbb Z}$ and each $n \in {\mathbb N}$ define the respective forward and backward weighted difference operators $\bDelta_n \bveps_{n,t} = \zeta_n \bveps_{n,t+1} - \bveps_{n,t}$ and $\bnab_n \bveps_{n,t} = \zeta_n \bveps_{n,t} - \bveps_{n,t-1}$ for all $t \in {\mathbb Z}$.  Negative powers of the weighted differences can be expressed as absolutely convergent sums given by
\begin{equation}
\label{nmb:e10}
{\bDelta_n}^{-k} \bveps_{n, t+k} = (-1)^k \mbox{$\sum_{r \in -1+{\mathbb N}}$} \mbox{$\binom{k-1+r}{r}$} \zeta_n^r \bveps_{n, t+k+r}
\end{equation}
for $0 < \lvert \zeta_n \rvert < 1$ and
\begin{equation}
\label{nmb:e11}
{\bnab_n}^{-k} \bveps_{n,t} = \mbox{$\sum_{\ell \in -1+{\mathbb N}}$} \mbox{$\binom{k-1+\ell}{\ell}$} \zeta_n^{-k-\ell} \bveps_{n, t-\ell}
\end{equation}
for $\lvert \zeta_n \rvert > 1$.  Let $\bfx_{t_0}$ be the observed initial value.  Define the truncated innovation series $\bveps_{n,t_0^+}$ and $\bveps_{n,t_0^-}$ by setting 
\begin{equation}
\label{nmb:e12}
	\bveps_{n,t_0^+,t} = \left\{\begin{array}{ll}
		\bfzero & \mbox{for } t \in t_0 + 1 - {\mathbb N} \\
		\bveps_{n,t} & \mbox{for } t \in t_0 + {\mathbb N} \end{array} \right. \quad \mbox{and} \quad \bveps_{n,t_0^-,t} = \left\{\begin{array}{ll}
		\bveps_{n,t} & \mbox{for } t \in t_0 +1 - {\mathbb N} \\
		\bfzero & \mbox{for } t \in t_0 + {\mathbb N}. \end{array} \right.
\end{equation}
If $\bfc \in Y$ we write $F^{-1} \bfc = \{ \bfb \in X \mid F \bfb = \bfc \}$ whether or not $F \in {\mathcal B}(X,Y)$ is invertible.

\section{The flow terminology}
\label{s:ft}

We assume there is some nominal time $t_0 \in {\mathbb Z}$ where $\bfx_{n,t_0}$ is known.  The \textit{downstream} values, $\{\bfx_{n,t_0+p}\}_{p \in {\mathbb N}}$ for a \textit{forward} flow and $\{\bfx_{n,t_0-p}\}_{p \in {\mathbb N}}$ for a \textit{backward} flow, are uniquely determined by $\bfx_{n,t_0}$ for each $n \in {\mathbb N}_\infty$.  The \textit{upstream} values are also uniquely defined when $n \in {\mathbb N} \Leftrightarrow \zeta_n \neq \infty$ but when $n = \infty \Leftrightarrow \zeta_\infty = \infty$ the \textit{upstream} values $\{ \bfx_{\infty,t_0-q} \}_{q \in {\mathbb N}}$ for the associated forward flow may not be uniquely determined.  The downstream direction points to the future for a forward flow and points to the past for a backward flow.

\paragraph{\textbf{The downstream forward flow when \boldmath $\lvert \zeta_n \rvert \in (1, \infty)$}}  Consider the downstream value $\bfx_{n,t}$ at some fixed time $t = t_0+p$ where $p \in {\mathbb N}$.  By repeated application of (\ref{nmb:e5}) we can work back upstream to express $\bfx_{n,t_0+p}$ in terms of the observed value $\bfx_{n,t_0}$.  We obtain
\begin{equation}
\label{ft:e1}
\bfx_{n,t_0+p} = (-1) \mbox{$\sum_{\ell = 0}^{p-1}$} (H_n^{-1})^{\ell+1} R_{n,-1} \bveps_{n,t_0+p-\ell} + (H_n^{-1})^p \bfx_{n,t_0}.
\end{equation}
Although the upstream values for $t = t_0 - q$ where $q \in {\mathbb N}$ have not been observed we can continue the recursion to express $\bfx_{n,t_0}$ in terms of these unknown upstream values to give
\begin{equation}
\label{ft:e2}
\bfx_{n,t_0} = (-1) \mbox{$\sum_{m=0}^{q-1}$} (H_n^{-1})^{m+1} R_{n,-1} \bveps_{n,t_0-m} + (H_n^{-1})^q \bfx_{n, t_0-q}
\end{equation}
for all $q \in {\mathbb N}$.  Taking the limit as $q \to \infty$ in (\ref{ft:e2}) gives
\begin{equation}
\label{ft:e3}
\bfx_{n,t_0} = (-1) \mbox{$\sum_{m \in -1+{\mathbb N}}$} (H_n^{-1})^{m+1} R_{n,-1} \bveps_{n,t_0-m} + \bfc_{n,t_0,-\infty}
\end{equation}
where $\bfc_{n,t_0,-\infty} = \lim_{q \to \infty} (H_n^{-1})^q \bfx_{n, t_0-q} \in X_n$ is a geometrically weighted boundary value in the far distant past.  The limit is justified in \cite[Theorem 4.1(i), p 8]{how2}.   We can use (\ref{ft:e1}) and (\ref{ft:e3}) to obtain the solution
\begin{equation}
\label{ft:e4}
\bfx_{n,t_0+p} = (-1) \mbox{$\sum_{\ell \in -1+{\mathbb N}}$} (H_n^{-1})^{\ell+1}R_{n,-1}\bveps_{n,t_0+p-\ell} + (H_n^{-1})^p \bfc_{n,t_0,-\infty}
\end{equation}
for all $p \in -1+{\mathbb N}$.   The downstream values are uniquely determined by $\bfc_{n,t_0, - \infty}$.  We write
\begin{equation*}
(\bfx_P)_{n,t_0+p} = (-1) \mbox{$\sum_{\ell \in -1+{\mathbb N}}$} (H_n^{-1})^{\ell+1}R_{n,-1}\bveps_{n,t_0+p-\ell}
\end{equation*}
to denote the particular cumulation series and
\begin{equation*}
(\bfx_C)_{n,t_0+p} = (H_n^{-1})^p \bfc_{n,t_0,-\infty}
\end{equation*}
to denote the complementary series.

\paragraph{\textbf{The downstream backward flow when \boldmath $\lvert \zeta_n \rvert \in (0, 1)$}}  Consider the downstream value $\bfx_{n,t}$ at some fixed time $t = t_0-p$ where $p \in {\mathbb N}$.  By repeated application of (\ref{nmb:e6}) we can work back upstream to express $\bfx_{n,t_0-p}$ in terms of the observed value $\bfx_{n,t_0}$.  We obtain
\begin{equation}
\label{ft:e5}
\bfx_{n,t_0-p} = \mbox{$\sum_{k=1}^p$} H_n^{k-1}R_{n,-1} \bveps_{n,t_0-p+k} + H_n^p \bfx_{n,t_0}.
\end{equation}
Although the upstream values for $t = t_0+q$ where $q \in {\mathbb N}$ have not been observed we can continue the recursion to express $\bfx_{n,t_0}$ in terms of these unknown upstream values to give
\begin{equation}
\label{ft:e6}
\bfx_{n,t_0} = \mbox{$\sum_{m=1}^q$} H_n^{m-1}R_{n,-1}\bveps_{n,t_0+m} + H_n^q \bfx_{n,t_0 + q}
\end{equation}
for all $q \in {\mathbb N}$.  Taking the limit as $q \to \infty$ in (\ref{ft:e6}) gives
\begin{equation}
\label{ft:e7}
\bfx_{n,t_0} = \mbox{$\sum_{m \in {\mathbb N}}$} H_n^{m-1} R_{n,-1} \bveps_{n,t_0+m} + \bfc_{n,t_0,\infty}
\end{equation}
where $\bfc_{n,t_0,\infty} = \lim_{q \to \infty} H_n^q \bfx_{n, t_0+q} \in X_n$ is a geometrically weighted boundary value in the far distant future.  The limit is justified in \cite[Theorem 4.1(ii), p 8]{how2}.  Now we can use (\ref{ft:e5}) and (\ref{ft:e7}) to obtain the solution
\begin{equation}
\label{ft:e8}
\bfx_{n,t_0-p} = \mbox{$\sum_{k \in {\mathbb N}}$} H_n^{k-1}R_{n,-1}\bveps_{n,t_0-p+k} + H_n^p \bfc_{n,t_0,\infty}
\end{equation}
for all $p \in -1+{\mathbb N}$.   The downstream values are uniquely determined by $\bfc_{n,t_0, \infty}$.  We write \begin{equation*}
(\bfx_P)_{n,t_0-p} = \mbox{$\sum_{k \in {\mathbb N}}$} H_n^{k-1}R_{n,-1}\bveps_{n,t_0-p+k}
\end{equation*}
for the particular cumulation series and
\begin{equation*}
(\bfx_C)_{n,t} = H_n^p \bfc_{n,t_0,\infty}
\end{equation*}
for the complementary series.

\paragraph{\textbf{The outward flow when \boldmath $\lvert \zeta_n \rvert = 1$}}  In this case we find an outward flow solution starting from the observed value at time $t_0$.  There are two branches---a forward flow branch and a backward flow branch.  For the forward branch the downstream value $\bfx_{n,t}$ is defined by
\begin{equation}
\label{ft:e9}
\bfx_{n,t_0+p} = (-1) \mbox{$\sum_{\ell = 0}^{p-1}$} (H_n^{-1})^{\ell+1} R_{n,-1} \bveps_{n,t_0+p-\ell} + (H_n^{-1})^p \bfc_{n,t_0}
\end{equation}
for all $p \in {\mathbb N}$ where $\bfc_{n,t_0} = \bfx_{n,t_0} \in X_n$ is the observed value.  The particular cumulation series is denoted by $(\bfx_P)_{n,t_0+p} = (-1) \mbox{$\sum_{\ell = 0}^{p-1}$} (H_n^{-1})^{\ell+1} R_{n,-1} \bveps_{n,t_0+p-\ell}$ and the complementary series is denoted by $(\bfx_C)_{n,t_0+p} = (H_n^{-1})^p \bfc_{n,t_0}$.  For the backward branch the downstream value $\bfx_{n,t}$ is defined by
\begin{equation}
\label{ft:e10}
\bfx_{n,t_0-p} = \mbox{$\sum_{k=1}^p$} H_n^{k-1}R_{n,-1} \bveps_{n,t_0-p+k} + H_n^p\bfc_{n,t_0}
\end{equation}
for all $p \in {\mathbb N}$ where $\bfc_{n,t_0} = \bfx_{n,t_0} \in X_n$ is the observed value.  The particular cumulation series is denoted by
\begin{equation*}
(\bfx_P)_{n,t_0-p} = \mbox{$\sum_{k=1}^p$} H_n^{k-1}R_{n,-1} \bveps_{n,t_0-p+k}
\end{equation*}
and the complementary series is written as
\begin{equation*}
(\bfx_C)_{n,t_0-p} = H_n^p\bfc_{n,t_0}.
\end{equation*}
For the outward flow all points $t \in t_0 \pm {\mathbb N}$ are downstream points and on each branch the associated downstream values $\bfx_{n,t_0 \pm p}$ for $p \in {\mathbb N}$ are uniquely determined by the observed initial value $\bfc_{n,t_0} = \bfx_{n,t_0}$.  All sums are finite.

\paragraph{\textbf{The downstream forward flow when \boldmath $\zeta_\infty = \infty$}}  Consider the downstream value $\bfx_{\infty,t_0+p}$ at some fixed time $t_0+p$ where $p \in {\mathbb N}$.  By repeated application of (\ref{nmb:e9}) we can use the \textit{remnant} propagating operator\footnote{If $0 \notin \sigma$ the remnant propagating operator is defined by the product $G_\infty = R_{\infty,0}A_1$ where  $R_{\infty,0} = R_\infty(0)$ is the value of the remnant resolvent at the origin.} to work back upstream to express $\bfx_{\infty,t_0+p}$ for each $p \in {\mathbb N}$ in terms of the observed value $\bfx_{\infty,t_0}$.  We obtain
\begin{equation}
\label{ft:e11}
\bfx_{\infty,t_0+p} = \mbox{$\sum_{\ell = 0}^{p-1}$} (-1)^{\ell} G_\infty^{\ell} R_{\infty,0} \bveps_{\infty,t_0+p-\ell} + (-1)^p G_\infty^p \bfx_{\infty,t_0}.
\end{equation}
Although the upstream values for $t = t_0-q$ where $q \in {\mathbb N}$ have not been observed we can continue the recursion to express $\bfx_{\infty,t_0}$ in terms of these unknown upstream values $\bfx_{\infty,t_0-q}$ for $q \in {\mathbb N}$.  This gives
\begin{equation}
\label{ft:e12}
\bfx_{\infty,t_0} = \mbox{$\sum_{m=0}^{q-1}$} (-1)^m G_\infty^mR_{\infty,0}\bveps_{\infty,t_0-m} + (-1)^q G_\infty^q \bfx_{\infty,t_0-q}
\end{equation}
for all $q \in {\mathbb N}$.  To show that the right hand side converges in the limit as $q \to \infty$ we will show that $R_\infty(z) = \sum_{\ell \in -1+{\mathbb N}} z^\ell R_{\infty,\ell} = \sum_{\ell \in -1+{\mathbb N}} z^\ell (-1)^{\ell}(R_{\infty,0}A_1)^{\ell}R_{\infty,0}$ is analytic for all $z \in {\mathbb C}$.  It follows that $G_\infty = R_{\infty,0}A_1$ is quasinilpotent with $\lVert G_\infty^k \rVert^{1/k} \to 0$ as $k \to \infty$ and that $R_\infty(z) = (I_X + zG_\infty)^{-1}R_{\infty,0}$ for all $z \in {\mathbb C}$.  If $\bveps$ is subexponential then
\begin{equation*}
\lim_{q \to \infty} \mbox{$\sum_{m=0}^q$} (-1)^m G_\infty^m R_{\infty,0}\bveps_{\infty,t_0-m} = \mbox{$\sum_{m \in -1 + {\mathbb N}}$} (-1)^m G_\infty^m R_{\infty,0}\bveps_{\infty,t_0-m}
\end{equation*}
is well defined.  Taking the limit as $q \to \infty$ in (\ref{ft:e12}) gives
\begin{equation}
\label{ft:e13}
\bfx_{\infty,t_0} = \mbox{$\sum_{m \in -1+{\mathbb N}}$} (-1)^m G_\infty^mR_{\infty,0}\bveps_{\infty,t_0-m} + \bfc_{\infty,t_0,-\infty}
\end{equation}
where the constant $\bfc_{\infty,t_0,-\infty} = \lim_{q \to \infty} (-1)^q G_\infty^q \bfx_{\infty,t_0 - q} \in X_\infty$ represents a geometrically weighted boundary value in the far distant past.  Now we can use (\ref{ft:e11}) and (\ref{ft:e13}) to obtain the downstream solution
\begin{equation}
\label{ft:e14}
\bfx_{\infty,t_0+p} = \mbox{$\sum_{\ell \in -1+{\mathbb N}}$} (-1)^{\ell} G_\infty^{\ell} R_{\infty,0} \bveps_{\infty,t_0+p-\ell} + (-1)^p G_\infty^p \bfc_{\infty,t_0,-\infty}
\end{equation}
for all $p \in {\mathbb N}$.  We write
\begin{equation*}
(\bfx_P)_{\infty,t_0+p} = \mbox{$\sum_{\ell \in -1+{\mathbb N}}$} (-1)^{\ell} G_\infty^{\ell} R_{\infty,0} \bveps_{\infty,t_0+p-\ell}
\end{equation*}
for the cumulation series and we denote the complementary series by
\begin{equation*}
(\bfx_C)_{\infty,t_0+p} = (-1)^p G_\infty^p \bfc_{\infty,t_0,-\infty}.
\end{equation*}

\paragraph{\textbf{The algebraic core}}  In order to derive a feasible time series solution as a directed flow for all $t \in {\mathbb Z}$ it is necessary to reconcile the observed value and the associated uniquely defined downstream flow with a compatible but unobserved upstream flow.  The algebraic core of the propagating operator is a key instrument in recovering a compatible upstream flow. The following lemma is taken from \cite{how2}.

\begin{lemma}[algebraic core]
\label{ft:lem1}
Let $U$ be a Banach space and let $G \in {\mathcal B}(U)$.  Define
\begin{equation*}
	{\mathcal C}_G(U) = \{ \bfu_0 \in U \mid \exists\ \{ \bfu_p \}_{p \in {\mathbb N}} \subset U \mbox{ with } {G\bfu_p = \bfu_{p-1}} \mbox{ for all } p \in {\mathbb N} \}.
\end{equation*}
The set ${\mathcal C}_G(U)$ is the algebraic core of $G$ and any sequence $\{ \bfu_p \}_{p \in -1+{\mathbb N}}$ with $G \bfu_p = \bfu_{p-1}$ for all $p \in {\mathbb N}$ is a compatible upstream orbit for $\bfu_0 \in {\mathcal C}_G(U)$.  Then:
\begin{enumerate}[(i)]
\item the algebraic core ${\mathcal C}_G(U)$ is a linear subspace;
\item $G({\mathcal C}_G(U)) = {\mathcal C}_G(U)$;
\item ${\mathcal C}_G(U)$ is the largest linear subspace $M \subset U$ satisfying $G(M) = M$;
\item if $G\vert_{{\mathcal C}_G(U)} \in {\mathcal B}({\mathcal C}_G(U))$ is injective then it is bijective and the compatible upstream orbit $G^{-p}\bfu$ is algebraically uniquely defined\,\footnote{The space ${\mathcal C}_G(U)$ need not be closed and there is no assertion that $G^{-1}$ is bounded on ${\mathcal C}_G(U)$.} for each $\bfu \in {\mathcal C}_G(U)$;
\item ${\mathcal C}_G(U) \subset G^\infty(U) \coloneqq \bigcap_{n \in {\mathbb N}} G^n(U)$ with ${\mathcal C}_G(U) = G^\infty(U)$ whenever $G(G^\infty(U)) = G^\infty(U)$ which is true, in particular, if $G$ is injective on $U$;
\item if $G$ is quasinilpotent with $\lVert G^p \rVert^{1/p} \to 0$ as $p \to \infty$ and $\bfu_0 \neq \bfzero$ with $G \bfu_p = \bfu_{p-1}$ for all $p \in {\mathbb N}$ then $\lVert \bfu_p \rVert^{1/p} \to \infty$ as $p \to \infty$ and the compatible upstream orbit $\{ \bfu_p\}_{p \in {\mathbb N}}$ is not subexponential;
\item if $G$ is nilpotent then ${\mathcal C}_G(U) = \{ \bfzero \}$.
\end{enumerate}
\end{lemma}

\textbf{Proof.}  Readers are referred to the proof in \cite{how2}.

\paragraph{\textbf{The upstream forward flow when \boldmath $\lvert \zeta_n \rvert \in (1,\infty)$}}   The observed value
\begin{equation*}
\bfx_{n,t_0} = (-1) \mbox{$\sum_{\ell \in -1+{\mathbb N}}$} (H_n^{-1})^{\ell+1}R_{n,-1}\bveps_{n,t_0-\ell} + \bfc_{n,t_0,-\infty} \in X_n
\end{equation*}
is determined by the upstream innovations $\{ \bveps_{n, t_0 - \ell} \}_{\ell \in -1+{\mathbb N}}$ and a geometrically weighted boundary value $\bfc_{n,t_0,-\infty} = \lim_{q \to \infty} (H_n^{-1})^q \bfx_{n,t_0-q} \in X_n$ from the far distant past.  A compatible upstream flow would need to be determined in the same way.  This requires
\begin{equation}
\label{ft:e15}
\bfx_{n,t_0-p} = (-1) \mbox{$\sum_{\ell \in -1+{\mathbb N}}$} (H_n^{-1})^{\ell+1}R_{n,-1}\bveps_{n,t_0-p-\ell} + \bfc_{n,t_0-p,-\infty} \in X_n
\end{equation}
for all $p \in {\mathbb N}$ where
\begin{equation}
\label{ft:e16}
\bfc_{n,t_0-p,-\infty} = \lim_{q \to \infty} (H_n^{-1})^q \bfx_{n, t_0-p-q} = \lim_{r \to \infty} (H_n^{-1})^{r-p} \bfx_{n,t_0-r} = (H_n^{-1})^{-p} \bfc_{n,t_0,-\infty} \in X_n.
\end{equation}
Now it follows from (\ref{ft:e15}) and (\ref{ft:e16}) that 
\begin{equation}
\label{ft:e17}
\bfx_{n,t_0-p} = (-1) \mbox{$\sum_{\ell \in -1+{\mathbb N}}$} (H_n^{-1})^{\ell+1}R_{n,-1}\bveps_{n,t_0-p-\ell} + H_n^p \bfc_{n,t_0,-\infty} \in X_n
\end{equation}
for all $p \in {\mathbb N}$.  We know $H_n:X_n \to X_n$ and $H_n^{-1}: X_n \to X_n$ and so $(H_n^{-1})\vert_{X_n} = (H_n\vert_{X_n})^{-1}$.  If we set $\bfu_0 = \bfc_{n,t_0,-\infty} \in X_n$ then $\bfu_p = H_n^p \bfu_0 \in X_n$ is the unique solution to the equations $H_n^{-1} \bfu_p = \bfu_{p-1}$ for all $p \in {\mathbb N}$.  Thus ${\mathcal C}_{H_n^{-1}}(X_n) = X_n$ and for each $\bfc_{n,t_0,-\infty} \in X_n$ the upstream value $\bfx_{n,t_0-p}$ is uniquely determined by (\ref{ft:e17}) for all $p \in {\mathbb N}$.

\paragraph{\textbf{The upstream backward flow when \boldmath $\lvert \zeta_n \rvert \in (0, 1)$}}  The observed value
\begin{equation*}
\bfx_{n,t_0} = \mbox{$\sum_{k \in {\mathbb N}}$} H_n^{k-1} R_{n,-1} \bveps_{n,t_0+k} + \bfc_{n,t_0,\infty} \in X_n
\end{equation*}
is determined by the upstream innovations $\{ \bveps_{n,t_0 +k} \}_{k \in {\mathbb N}}$ and a geometrically weighted boundary value $\bfc_{n,t_0,\infty} = \lim_{q \to \infty} H_n^q \bfx_{n,t_0+q} \in X_n$ from the far distant future.  Clearly a compatible upstream flow would need to be determined in the same way.  This requires
\begin{equation}
\label{ft:e18}
\bfx_{n,t_0+p} = \mbox{$\sum_{k \in {\mathbb N}}$} H_n^{k-1} R_{n,-1} \bveps_{n,t_0+p+k} + \bfc_{n,t_0+p,\infty} \in X_n
\end{equation}
for all $p \in {\mathbb N}$ where
\begin{equation}
\label{ft:e19}
\bfc_{n,t_0+p,\infty} = \lim_{q \to \infty} H_n^q \bfx_{n,t_0+p+q} = \lim_{r \to \infty} H_n^{r-p} \bfx_{n,t_0+r} = (H_n^{-1})^p \bfc_{n,t_0,\infty} \in X_n.
\end{equation}
Now it follows from (\ref{ft:e18}) and (\ref{ft:e19}) that 
\begin{equation}
\label{ft:e20}
\bfx_{n,t_0+p} = \mbox{$\sum_{k \in {\mathbb N}}$} H_n^{k-1} R_{n,-1} \bveps_{n,t_0+p+k} + H_n^{-p} \bfc_{n,t_0,\infty} \in X_n
\end{equation}
for all $p \in {\mathbb N}$.  We know $H_n:X_n \to X_n$ and $H_n^{-1}: X_n \to X_n$ and so $(H_n\vert_{X_n})^{-1} = (H_n^{-1})\vert_{X_n}$. If we set $\bfu_0 = \bfc_{n,t_0,\infty} \in X_n$ then $\bfu_p = H_n^{-p} \bfu_0 \in X_n$ is the unique solution to the equations $H_n \bfu_p = \bfu_{p-1}$ for all $p \in {\mathbb N}$.  Thus ${\mathcal C}_{H_n}(X_n) = X_n$ and for each $\bfc_{n,t_0,\infty} \in X_n$ the upstream value $\bfx_{n,t_0+p}$ is uniquely determined by (\ref{ft:e20}) for all $p \in {\mathbb N}$.

\paragraph{\textbf{The upstream forward flow when \boldmath $\zeta_\infty = \infty$}}  The observed value
\begin{equation*}
\bfx_{\infty,t_0} = \mbox{$\sum_{\ell \in -1+{\mathbb N}}$} (-1)^\ell G_\infty^\ell R_{\infty,0}\bveps_{\infty,t_0-\ell} + \bfc_{\infty,t_0,-\infty} \in X_\infty
\end{equation*}
is determined by the upstream innovations $\{ \bveps_{\infty,t_0 - \ell} \}_{\ell \in -1+{\mathbb N}}$ and a geometrically weighted boundary value $\bfc_{\infty,t_0,-\infty} = \lim_{q \to \infty} (-1)^q G_\infty^q \bfx_{\infty,t_0 - q} \in X_\infty$ from the far distant past.  The operator $G_\infty$ is the remnant propagating operator defined in Section~\ref{s:nmb}.  A compatible upstream flow would require
\begin{equation}
\label{ft:e21}
\bfx_{\infty,t_0-p} = \mbox{$\sum_{\ell \in -1+{\mathbb N}}$} (-1)^\ell G_\infty^\ell R_{\infty,0}\bveps_{\infty,t_0-p-\ell} + \bfc_{\infty,t_0-p,-\infty} \in X_\infty
\end{equation}
where $\bfc_{\infty,t_0-p,-\infty} = \lim_{q \to \infty} (-1)^q G_\infty^q \bfx_{\infty,t_0-p-q} \in X_\infty$.  Thus we require
\begin{equation}
\label{ft:e22}
(-1)^p G_\infty^p \bfc_{\infty,t_0-p,-\infty} = \lim_{q \to \infty} (-1)^{p+q} G_\infty^{p+q} \bfx_{\infty,t_0-p-q} = \lim_{r \to \infty} (-1)^r G_\infty^r \bfx_{\infty,t_0-r} = \bfc_{\infty,t_0,-\infty} \in X_\infty
\end{equation}
for all $p \in {\mathbb N}$.  The operator $G_\infty$ is not invertible and so we cannot solve this equation directly\footnote{Solutions to (\ref{ft:e22}) can always be found if the boundary constant $\bfc_{\infty,t_0,-\infty}$ lies in the algebraic core of the restricted propagating operator $G_\infty \vert_{X_\infty}$.  These solutions may or may not be uniquely defined.}.  The usual convention is to write $\bfc_{\infty,t_0-p,-\infty} = (-1)^pG_\infty^{-p}\bfc_{\infty,t_0,-\infty}$ to denote the set of all possible solutions to the equation $(-1)^p G_\infty^p \bfc_{\infty,t_0-p,-\infty} = \bfc_{\infty,t_0,-\infty}$.  Using this notation we could rewrite (\ref{ft:e21}) in the form
\begin{equation}
\label{ft:e23}
\bfx_{\infty,t_0-p} = \mbox{$\sum_{\ell \in -1+{\mathbb N}}$} (-1)^\ell G_\infty^\ell R_{\infty, 0}\bveps_{\infty,t_0-p-\ell} + (-1)^pG_\infty^{-p}\bfc_{\infty,t_0,-\infty} \in X_\infty
\end{equation}
for all $p \in {\mathbb N}$.  However this form is not in itself an explicit solution to the upstream flow problem.  In the first place we must be able to find a solution to (\ref{ft:e22}) for all $p \in {\mathbb N}$.  This means it is necessary to have $\bfc_{\infty,t_0,-\infty} \in G_\infty^\infty(X_\infty) = \bigcap_{p \in -1+{\mathbb N}} G_\infty^p(X_\infty)$.   Therefore the constant $\bfc_{\infty,t_0,-\infty}$ must lie in the hyperrange of $G_\infty \vert_{X_\infty}$.  In the second place the individual solutions for each $p \in {\mathbb N}$ must be linked to create a valid flow.  The condition $\bfc_{\infty,t_0,-\infty} \in G_\infty^\infty(X_\infty)$ is necessary but not sufficient.  Let $C=\mathcal C_{G_\infty}(X_\infty)$ denote the algebraic core of the operator $G_\infty$.  If we set $\bfu_0 = \bfc_{\infty,t_0,-\infty}$ and define $\bfu_p = \bfc_{\infty,t_0-p,-\infty}$ for all $p \in {\mathbb N}$ then we can define a compatible upstream flow if there exists a sequence $\{ \bfu_p\}_{p \in -1+{\mathbb N}} \subset C$ such that $(-1)G_\infty \bfu_p = \bfu_{p-1}$ for all $p \in {\mathbb N}$.  It follows that a compatible upstream flow can be found if and only if $\bfc_{\infty,t_0,-\infty} = \bfu_0 \in C$.  In general, the formula
\begin{equation}
\label{ft:e24}
\bfx_{\infty,t_0-p} = \mbox{$\sum_{\ell \in -1+{\mathbb N}}$} (-1)^\ell G_\infty^\ell R_{\infty,0}\bveps_{\infty,t_0-p-\ell} + (-1)^pG_\infty^{-p}\bfc_{\infty,t_0,-\infty}
\end{equation}
for all $p \in {\mathbb N}$ where $\bfc_{\infty,t_0,-\infty} \in C$ is not a solution to the upstream flow problem \textit{per se} but simply provides a suitable framework for construction of a viable solution.

If the restricted operator $G_\infty\vert_C \in {\mathcal B}(C)$ is injective then for each $\bfu_0 \in C$ there is precisely one solution to the equation $(-1)G_\infty \bfu_p = \bfu_{p-1} \in C$ for all $p \in {\mathbb N}$.  Injectivity of $G_\infty|_C$, together with $G_\infty(C)=C$, makes the algebraic inverse $(G_\infty\vert_C)^{-1}$ well-defined.  Thus, whenever $G_\infty|_C$ is injective, negative powers in the upstream-flow formul{\ae} denote powers of the algebraic inverse $(G_\infty|_C)^{-1}:C\to C$ and so (\ref{ft:e24}) provides a unique solution to the upstream flow problem for each choice of $\bfc_{\infty,t_0,-\infty} \in C$.  If $G_\infty\vert_C$ is not injective then for each $\bfu_0 \in C$ the equation $(-1)G_\infty \bfu_p = \bfu_{p-1} \in C$ has infinitely many solutions $\bfu_p \in C$ for all $p \in {\mathbb N}$.  In this case we may construct a valid upstream flow for each fixed choice of $\bfu_0 = \bfc_{\infty,t_0,-\infty} \in C$ by inductively choosing a suitable solution $\bfu_p \in C$ to the equation $(-1)G_\infty \bfu_{p} = \bfu_{p-1}$ and setting $(\bfx_C)_{\infty,t_0-p} = \bfu_p$ for each $p \in {\mathbb N}$.

\begin{remark}
\label{ft:rem1}
The restriction to $C$ is important.  If the unrestricted operator $G_\infty$ is not injective we can show that it is not surjective either.  We know that $G_\infty$ is quasinilpotent with {$\lim_{p \to \infty} \| G_\infty^p \|^{1/p} = 0$.}  Therefore the spectral radius is zero.  If  we assume that $G_\infty$ is not injective then we can find $\bfx \neq \bfzero$ such that $G_\infty \bfx = \bfzero$.  It follows that $\sigma(G_\infty) = \{ 0 \}$.  We can now prove that $G_\infty^*$ is injective by showing that if $G_\infty^* \bff = \bfzero$ for some linear functional $\bff \in X^*$, then $\bff = \bfzero$.  If $G_\infty^*\bff = \bfzero$ then $\langle G_\infty^*\bff, \bfx \rangle = 0$ for all $\bfx \in X$.  It follows that $\langle \bff, G_\infty\bfx \rangle = 0$ for all $\bfx \in X$.  Now suppose $G_\infty$ is surjective.  If so then for each $\bfy \in X$ there is some $\bfx \in X$ such that $\bfy = G_\infty \bfx$.  Therefore $\langle \bff, \bfy \rangle = 0$ for all $\bfy \in X$ and so $\bff = \bfzero \in X^*$.  Thus $G_\infty^*\bff = \bfzero \Rightarrow \bff = \bfzero$.  This means that $\ker(G_\infty^*) = \{ \bfzero\}$ and so $G_\infty^*$ is injective.  We have assumed that the operator $G_\infty \in {\mathcal B}(X)$ is surjective and so the Open Mapping Theorem tells us that $G_\infty$ maps open sets onto open sets.  Therefore $G_\infty$ maps the unit ball onto an open neighbourhood of $\bfzero$.   Thus there is some $\delta > 0$ such that $\{ \bfy \in X \mid \| \bfy \| < \delta \} \subseteq \{ G_\infty(\bfx) \in X \mid \| \bfx \| < 1\}$.  It follows that $\| G_\infty^*\bff \| = \sup_{\| \sbfx \| \leq 1} \lvert  \langle G_\infty^*\bff, \bfx \rangle \rvert = \sup_{\| \sbfx \| \leq 1} \lvert  \langle \bff, G_\infty \bfx \rangle \rvert \geq \sup_{\| \sbfy \| \leq \delta} \lvert \langle \bff, \bfy \rangle \rvert = \delta \sup_{\| \sbfy \| \leq 1} \lvert \langle \bff, \bfy \rangle \rvert = \delta \| \bff \|$.  Therefore $\| G_\infty^* \bff \| \geq \delta \| \bff \|$.  Hence $\lVert (G_\infty^*)^p \rVert \geq \delta^p$.  Therefore $G_\infty^*$ is not quasinilpotent.  Hence $G_\infty$ is not quasinilpotent.  This is a contradiction.  Therefore $G_\infty$ cannot be surjective if it is not injective.
\end{remark}

\section{A generic example}
\label{s:ge}

We illustrate the underlying ideas with a generic example.

\begin{example}
\label{ex:1}

{\rm Let $S = X = Y = \ell^1$ and let $\{ r_k \}_{k \in {\mathbb N}}$ be a known sequence with $0 < r_k < 1$ and $r_k^{1/k} \downarrow 0$ as {$k \uparrow \infty$}.   Let  $A_0 \coloneqq I \in {\mathcal B}(S)$ be the identity operator and $A_1 \coloneqq W \in {\mathcal B}(S)$ where $W$ is defined with respect to the standard basis $\{ \bfe_j\}_{j \in {\mathbb N}}$ by the infinite matrix
\begin{equation*}
W \coloneqq \left[ \begin{array}{r|rr|rrr|rrrr|rrrrr|r}
0 & r_1 & 0 & 0 & 0 & 0 & 0 & 0 & 0 & 0 & 0 & 0 & 0 & 0 & 0 & \cdots \\ \hline
0 & 0 & 0 & r_2 & 0 & 0 & 0 & 0 & 0 & 0 & 0 & 0 & 0 & 0 & 0 & \cdots \\ 
0 & 0 & -1 & 0 & r_1 & 0 & 0 & 0 & 0 & 0 & 0 & 0 & 0 & 0 & 0 & \cdots \vspace{0.5mm} \\ \hline
0 & 0 & 0 & 0 & 0 & 0 & r_3 & 0 & 0 & 0 & 0 & 0 & 0 & 0 & 0 & \cdots \\ 
0 & 0 & 0 & 0 & -1 & 0 & 0 & r_2 & 0 & 0 & 0 & 0 & 0 & 0 & 0 & \cdots \\
0 & 0 & 0 & 0 & 0 & -\frac{1}{2} & 0 & 0 & \frac{r_1}{2} & 0 & 0 & 0 & 0 & 0 & 0 & \cdots \vspace{0.5mm} \\ \hline 
0 & 0 & 0 & 0 & 0 & 0 & 0 & 0 & 0 & 0 & r_4 & 0 & 0 & 0 & 0 & \cdots \\
0 & 0 & 0 & 0 & 0 & 0 & 0 & -1 & 0 & 0 & 0 & r_3 & 0 & 0 & 0 & \cdots \\
0 & 0 & 0 & 0 & 0 & 0 & 0 & 0 & -\frac{1}{2} & 0 & 0 & 0 & \frac{r_2}{2} & 0 & 0 & \cdots \\
0 & 0 & 0 & 0 & 0 & 0 & 0 & 0 & 0 & -\frac{1}{3} & 0 & 0 & 0 & \frac{r_1}{3} & 0 & \cdots \vspace{0.5mm} \\ \hline
0 & 0 & 0 & 0 & 0 & 0 & 0 & 0 & 0 & 0 & 0 & 0 & 0 & 0 & 0 & \cdots \\
0 & 0 & 0 & 0 & 0 & 0 & 0 & 0 & 0 & 0 & 0 & -1 & 0 & 0 & 0 & \cdots \\
0 & 0 & 0 & 0 & 0 & 0 & 0 & 0 & 0 & 0 & 0 & 0 & -\frac{1}{2} & 0 & 0 & \cdots \\
0 & 0 & 0 & 0 & 0 & 0 & 0 & 0 & 0 & 0 & 0 & 0 & 0 & -\frac{1}{3} & 0 & \cdots \\
0 & 0 & 0 & 0 & 0 & 0 & 0 & 0 & 0 & 0 & 0 & 0 & 0 & 0 & -\frac{1}{4} & \cdots \vspace{0.5mm} \\ \hline
\vdots & \vdots & \vdots & \vdots & \vdots & \vdots & \vdots & \vdots & \vdots & \vdots & \vdots & \vdots & \vdots & \vdots & \vdots & \ddots \end{array} \right].
\end{equation*} 
The spectral set for $A(z) = I + zW$ is $\sigma = {\mathbb N} \cup \{\infty\} = {\mathbb N}_\infty$ where we recall that $\infty \in \sigma$ if and only if $A_1 = W$ is singular.  The points $\zeta_n = n$ for $n \in {\mathbb N}$ are isolated essential singularities for $R(z) = (I + zW)^{-1}$.  The associated spectral projections $P_n \in {\mathcal B}(S)$ are defined by
\begin{align*}
P_1 \bfe_j & \coloneqq \left\{ \begin{array}{ll}
\bfe_j & \mbox{ if } j = 3,5,8,12,17,23,30,\ldots \\
\bfzero & \mbox{ otherwise, } \end{array} \right. \\
P_2 \bfe_j & \coloneqq \left\{ \begin{array}{ll}
\bfe_j & \mbox{ if } j = 6,9,13,18,24,31,39,\ldots \\
\bfzero & \mbox{ otherwise, } \end{array} \right. \\
P_3 \bfe_j & \coloneqq \left\{ \begin{array}{ll}
\bfe_j & \mbox{ if } j = 10,14,19,25,32,40,49,\ldots \\
\bfzero & \mbox{ otherwise, } \end{array} \right. \\
& \hspace{3cm} \vdots
\end{align*}
and so on.  The corresponding closed subspaces $S_n = P_n(X) \subset S$ are defined by
\begin{align*}
S_1 & \coloneqq \overline{\mbox{span}} \{ \bfe_3, \bfe_5, \bfe_8, \bfe_{12}, \bfe_{17}, \bfe_{23}, \bfe_{30}, \ldots \}  \\
S_2 & \coloneqq \overline{\mbox{span}} \{ \bfe_6, \bfe_9, \bfe_{13}, \bfe_{18}, \bfe_{24}, \bfe_{31}, \bfe_{39}, \ldots \} \\
S_3 & \coloneqq \overline{\mbox{span}} \{ \bfe_{10}, \bfe_{14}, \bfe_{19}, \bfe_{25}, \bfe_{32}, \bfe_{40}, \bfe_{49}, \ldots \} \\
& \hspace{3cm} \vdots
\end{align*}
and so on.  Let $j(n,k) \coloneqq [n^2 + (2k+1)n + k^2 - k + 2]/2$ for each $n, k \in {\mathbb N}$.  The definitions can now be written more concisely as
\begin{equation*}
P_n \bfe_j \coloneqq \left\{ \begin{array}{ll}
\bfe_j & \mbox{ if } j = j(n,k) \mbox{ for some } k \in {\mathbb N} \\
\bfzero & \mbox{ otherwise } \end{array} \right. \quad \mbox{and} \quad S_n \coloneqq \overline{\mbox{span}} \{ \bfe_{j(n,k)}\}_{k \in {\mathbb N}}\end{equation*}
for each $n \in {\mathbb N}$.  The point $\zeta_\infty = \infty$ is also a singularity for $R(z) = (I + zW)^{-1}$ but is not an isolated singularity.  Nevertheless there is an associated projection $P_\infty \in {\mathcal B}(S)$ defined relative to $\{ \bfe_j \}_{j \in {\mathbb N}}$ by
\begin{equation*}
P_\infty \bfe_j \coloneqq \left\{ \begin{array}{ll}
\bfe_j & \mbox{ if } j = 1,2,4,7,11,16,22,\ldots \\
\bfzero & \mbox{ otherwise, } \end{array} \right.
\end{equation*}
and a corresponding closed subspace $S_\infty \coloneqq P_\infty (S)$ defined by
\begin{equation*}
S_\infty \coloneqq \overline{\mbox{span}}\{ \bfe_1, \bfe_2, \bfe_4, \bfe_7, \bfe_{11}, \bfe_{16}, \bfe_{22}, \cdots \}.
\end{equation*}
Let $j(\infty,k) \coloneqq [k^2 - k + 2]/2$ for each $k \in {\mathbb N}$.  The definitions can now be written more concisely as
\begin{equation*}
P_\infty \bfe_j \coloneqq \left\{ \begin{array}{ll}
\bfe_j & \mbox{ if } j = j(\infty,k) \mbox{ for some } k \in {\mathbb N} \\
\bfzero & \mbox{ otherwise.} \end{array} \right. \quad \mbox{and} \quad S_\infty \coloneqq \overline{\mbox{span}} \{ \bfe_{j(\infty,k)} \}_{k \in {\mathbb N}}.
\end{equation*}

For the singularity at $\zeta_n = n$ when $n \in {\mathbb N}$ the spectral projection can be defined directly using the formula $P_n \coloneqq R_{n,-1}A_1 = R_{n,-1}W \in {\mathcal B}(S)$ where $R_{n,-1}$ is the residue in the Laurent series for $R(z)$ centred at $\zeta_n$.  For the singularity at $\zeta_\infty = \infty$ there is no such direct definition because there is no Laurent series for $R(z)$ centred at $\zeta_\infty$.  Consider an alternative procedure.  Define the cumulative projections ${\mathfrak P}_r \coloneqq \sum_{n=1}^r P_n \in {\mathcal B}(S)$ for each $r \in {\mathbb N}$.  {Since ${\mathfrak P}_r \neq \bigzero$ is a projection $\lVert {\mathfrak P}_r \rVert \geq 1$.  If $\bfx = \sum_{j \in {\mathbb N}} x_j \bfe_j \in S$, where $x_j \in {\mathbb C}$, then
\begin{equation*}
\lVert {\mathfrak P}_r \bfx \rVert \leq \mbox{$\sum_{n=1}^r$}  \lVert P_n \bfx \rVert = \mbox{$\sum_{n=1}^r \sum_{k \in {\mathbb N}}$} \lvert x_{j(n,k)} \rvert \leq \mbox{$\sum_{j \in {\mathbb N}}$} \lvert x_j \rvert = \lVert \bfx \rVert \Rightarrow \lVert {\mathfrak P}_r \rVert \leq 1.
\end{equation*}
Therefore $\|{\mathfrak P}_r \| = 1$.  Thus ${\mathfrak P} \coloneqq \mbox{{\bf s}\textendash lim}_{r \to \infty} {\mathfrak P}_r = \sum_{\mbox{\bf \scriptsize s}, n \in {\mathbb N}} P_n \in {\mathcal B}(S)$ is a well defined projection.  Define} $P_\infty \coloneqq {\mathfrak P}^c = I - {\mathfrak P} \in {\mathcal B}(S)$ and $S_\infty \coloneqq P_\infty(S) = {\mathfrak P}^c(S) = (I - {\mathfrak P})(S)$.  We shall refer to $P_\infty$ as the \textit{remnant} projection and $S_\infty$ as the \textit{remnant} subspace.  

For each $n \in {\mathbb N}_\infty$ let $I_n \in {\mathcal B}(S_n)$ denote the identity operator and let $U_n \in {\mathcal B}(S_n)$ be the quasinilpotent operator defined relative to the basis $\{ \bfe_{j(n,k)} \}_{k \in {\mathbb N}}$ by the infinite matrix
\begin{equation*}
U_n \coloneqq \left[ \begin{array}{rrrrrr}
0 & r_1 & 0 & 0 & 0 & \cdots \\
0 & 0 & r_2 & 0 & 0 & \cdots \\
0 & 0 & 0 & r_3 & 0  & \cdots \\
0 & 0 & 0 & 0 & r_4 & \cdots \\
0 & 0 & 0 & 0 & 0& \cdots \\
\vdots & \vdots & \vdots & \vdots & \vdots & \ddots \end{array} \right].
\end{equation*}
Elementary algebra shows that $\lVert U_n^k \rVert = r_1r_2 \cdots r_k \leq r_k \Rightarrow \lVert U_n^k\rVert^{1/k} \leq r_k^{1/k} \downarrow 0$ as $k \uparrow \infty$.  For each $n \in {\mathbb N}$ define $W_n \in {\mathcal B}(S_n)$ by setting
\begin{equation}
\label{ge:e1}
W_n = n^{-1}(U_n - I_n).
\end{equation}
For each $n \in {\mathbb N}$ we have $A_0(S_n) \subset S_n$ and $A_1(S_n) \subset S_n$.  Thus the restricted operators $A_0\vert_{S_n} \coloneqq I_n$ and $A_1\vert_{S_n} \coloneqq W_n \in {\mathcal B}(S_n)$ are well defined.  It follows that $A(z)(S_n) \subset S_n$ for all $n \in {\mathbb N}$ and hence the restricted characteristic function $A(z)\vert_{S_n}  \in {\mathcal B}(S_n)$ is well defined.  The resolvent operator $R(z) = A(z)^{-1} \in {\mathcal B}(S)$ is well defined for all $z \in {\mathbb C} \setminus \sigma$ and so we must have $R(z)(S_n) \subset S_n$ for all $n \in {\mathbb N}$.  Thus the restricted resolvent $R(z)\vert_{S_n} \in {\mathcal B}(S_n)$ is also well defined.

For each $n \in {\mathbb N}$ we have $A(z)\vert_{S_n} = I_n + zW_n = (I_n + nW_n) + (z-n)W_n = U_n + (z-n)W_n$.  We have $W_n = (-1)n^{-1}(I_n - U_n)$ from which it follows that $W_n^{-1} = (-1)n(I_n + U_n + U_n^2 + \cdots)$ is well defined.  Therefore
\begin{align}
\label{ge:e2}
R(z)\vert_{S_n} & = [U_n + (z - n)W_n]^{-1} \nonumber \\
& = (z - n)^{-1}W_n^{-1} - (z - n)^{-2}W_n^{-1}(U_nW_n^{-1}) + (z - n)^{-3}W_n^{-1}(U_nW_n^{-1})^2 \cdots
\end{align}
for all $z \neq n$.  The convergence is justified because $\| (U_nW_n^{-1})^k\|^{1/k} \leq r_k^{1/k}  \lVert W_n^{-1} \rVert \downarrow 0$ as $k \uparrow \infty$.  Thus $(U_nW_n^{-1})$ is also quasinilpotent.   Therefore the singular part of $R(z)$ at $\zeta_n$ is 
\begin{equation*}
R_{n, \mbox{\scriptsize\textup{sg}}}(z) = R(z)\vert_{S_n}P_n = [U_n + (z - n)W_n]^{-1}P_n \in {\mathcal B}(S).
\end{equation*}
Hence $R_{n, \mbox{\scriptsize\textup{sg}}}(z)$ has an isolated singularity at $\zeta_n = n$ but is otherwise analytic.  The Laurent series (\ref{ge:e2}) shows that $R_{n,-1}\vert_{S_n} = W_n^{-1} \in {\mathcal B}(S_n)$ and hence that $R_{n,-1} = W_n^{-1}P_n \in {\mathcal B}(S)$.
   
For $n = \infty$ we have $A(z)\vert_{S_\infty} = I_\infty + zU_\infty$ and so
\begin{equation}
\label{ge:e3}
R(z)\vert_{S_\infty} = [I_\infty + zU_\infty]^{-1} =  I_\infty - zU_\infty + z^2U_\infty^2 - \cdots 
\end{equation}
for all $z \in {\mathbb C}$.  It follows that $R(z)\vert_{S_\infty} \in {\mathcal B}(S_\infty)$ is analytic for all $z \in {\mathbb C}$.  The original definition shows that
\begin{align}
\label{ge:e4}
A(z) & = I + zW \nonumber \\
& = [I_\infty + zU_\infty]P_\infty + \mbox{$\sum_{n \in {\mathbb N}}$} [U_n + (z - n)W_n]P_n 
\end{align}
and because $P_mP_n = \bigzero$ for $m \neq n$ we have
\begin{align}
\label{ge:e5}
R(z) & = [I + zW]^{-1} \nonumber \\
& = [I_\infty + zU_\infty]^{-1}P_\infty + \mbox{$\sum_{n \in {\mathbb N}}$} [U_n + (z - n)W_n]^{-1}P_n \nonumber \\
& = [I_\infty + zU_\infty]^{-1}P_\infty + \mbox{$\sum_{n \in {\mathbb N}}$} R_{n, \mbox{\scriptsize\textup{sg}}}(z)
\end{align}
for all $z \in {\mathbb C} \setminus \sigma$.  Define $R_\infty(z) \coloneqq R(z)P_\infty$ for $z \in {\mathbb C} \setminus \sigma$ with $R_\infty(\zeta_n) = R_{n, \mbox{\scriptsize\textup{rg}}}(\zeta_n)P_\infty$ for all $n \in {\mathbb N}$.  It follows from (\ref{ge:e5}) that $R_\infty(z) = P_\infty [I_\infty + zU_\infty]^{-1}P_\infty$ for all $z \in {\mathbb C}$.   Because $R_\infty(z)$ consists entirely of a singular part we write $R_\infty(z) = R_{\infty, \mbox{\scriptsize\textup{sg}}}(z)$.  {The Laurent series (\ref{ge:e3}) shows that $R_{\infty,0}\vert_{S_\infty} = I_\infty \in {\mathcal B}(S_\infty)$ and hence that $R_{\infty,0} = P_\infty \in {\mathcal B}(S)$.  Let $t_0 = 0$ be the initial time.}  The projected flows are an outward flow when $\zeta_1 = 1$ for each $\bfc_{1,0} \in S_1$ given by
\begin{equation}
\label{ge:e6}
\bfx_{1,t} =  \mbox{$\sum_{\ell=0}^{t-1}$}\, (-1)^{\ell} W_1^{\ell} \bveps_{1,t-\ell} + (-1)^t W_1^t \bfc_{1,0} \in S_1
\end{equation}
for all $t \in {\mathbb N}$ and
\begin{equation}
\label{ge:e7}
\bfx_{1,t} = \mbox{$\sum_{k=1}^{-t}$}\, (-1)^{k-1} W_1^{-k} \bveps_{1,t+k} + (-1)^t W_1^t \bfc_{1,0} \in S_1
\end{equation}
for all $t \in - {\mathbb N}$; a forward flow when $\zeta_n = n \in 1+{\mathbb N}$ for each $\bfc_{n,0,-\infty} \in S_n$ given by
\begin{equation}
\label{ge:e8}
\bfx_{n,t} = \mbox{$\sum_{\ell \in -1+{\mathbb N}}$}\, (-1)^{\ell} W_n^{\ell} \bveps_{n,t-\ell} + (-1)^t W_n^t \bfc_{n,0,-\infty} \in S_n
\end{equation}
for all $t \in {\mathbb Z}$; and a forward flow when $\zeta_\infty = \infty$ for each $\bfc_{\infty,0,-\infty} \in {\mathcal C}_{U_\infty}(S_\infty)$ given by
\begin{equation}
\label{ge:e9}
\bfx_{\infty,t} = \mbox{$\sum_{\ell \in -1+{\mathbb N}}$}\, (-1)^\ell U_\infty^{\ell} \bveps_{\infty,t-\ell} + (-1)^t U_\infty^t \bfc_{\infty,0,-\infty} \in S_\infty
\end{equation}
for all $t \in -1+{\mathbb N}$.  Note that
\begin{enumerate}[(i)]
\item $H_n\vert_{S_n} = (\zeta_n I - R_{n,-1}A_{n,0})\vert_{S_n} = nI_n - W_n^{-1}(I_n + nW_n) = -W_n^{-1}$ for each $n \in {\mathbb N}$;
\item $G_\infty\vert_{S_\infty} = U_\infty$; 
\item ${\mathcal C}_{U_\infty}(S_\infty) = \{ \bfu_\infty \in X_\infty \mid \sum_{k \in {\mathbb N}} \lvert u_{\infty,j(\infty,k)} \rvert/ (r_k \cdots r_{k+p-1}) < \infty$ for each $p \in {\mathbb N} \}$;
\item $S_n \cong \ell^1$ for each $n \in {\mathbb N}_\infty$.  $\hfill \Box$
\end{enumerate}}  
\end{example}

\section{An example where the ordered norm-convergent reconstruction fails}
\label{s:srf}

Nonzero boundary conditions on infinitely many components may not yield a Banach-space-valued solution at every time, even when they yield a valid initial value.

\begin{example}
\label{ex:2}
{\rm Let $S=\ell^2$.  Let $A_0=I \in {\mathcal B}(S)$ be the identity and let $A_1=-T \in {\mathcal B}(S)$ where $T \bfe_n=(n+1)^{-1}\bfe_n$ for all $n \in {\mathbb N}$.  Thus $A(z) = I - zT$ for all $z \in {\mathbb C}$.  We consider the system response when $\bveps_t = \bfzero$ for all $t \in {\mathbb Z}$.  The spectral set is $\sigma(A) = \{\zeta_n\}_{n \in {\mathbb N}_\infty}$ where $\zeta_n = n+1$ for all $n \in {\mathbb N}$ and $\zeta_\infty = \infty$.  We have $S_n = \mbox{span}\{ \bfe_n \}$ and $S_\infty = \{ \bfzero \}$.  {Therefore $\sum_{\mbox{\bf \scriptsize s}, n \in {\mathbb N}} P_n = I_S$} and $P_\infty = \bigzero$.  We will ignore the trivial $S_\infty$ component.  Suppose $\bfx_{n,0} = (n+1)^{-1}\bfe_n$ for each $n \in {\mathbb N}$.  The component solutions are $\bfx_n \in S_n^{\mathbb Z}$ where $\bfx_{n,t}=(n+1)^{-t-1}\bfe_n \in S_n$ for all $t \in {\mathbb Z}$ and each $n \in {\mathbb N}$ and the reconstructed solution is $(\bfx_n)_{n \in {\mathbb N}} \in {\mathfrak S}^{\mathbb Z}$ where ${\mathfrak S} = \prod_{n \in {\mathbb N}} S_n$ is the locally convex direct product.  We have $\sum_{n \in {\mathbb N}} (n+1)^{-t-1}\bfe_n \in S$ for $t \in -1+{\mathbb N}$ but $\sum_{n \in {\mathbb N}} (n+1)^{-t-1}\bfe_n \notin S$ for $t \in -{\mathbb N}$.  Therefore $(\bfx_n)_{n \in {\mathbb N}} \notin S^{\mathbb Z}$.  If we suppose $\bfx_{n,0} = a_n \bfe_n$ where $\sum_{n \in {\mathbb N}} (n+1)^{2p} |a_n|^2 < \infty$ for all $p \in {\mathbb N}$ then $\bfx_{n,t} = (n+1)^{-t}a_n \bfe_n$ and the ordered norm-convergent reconstruction succeeds.  For instance the choice $a_n = e^{-n^2}$ is sufficient to ensure the required convergence.} $\hfill \Box$
\end{example}

\section{A rationale for the key assumption}
\label{s:rka}

In order to define the remnant resolvent we assumed that the operators ${\mathfrak P} \in {\mathcal B}(X)$ and ${\mathfrak Q} \in {\mathcal B}(Y)$ are projections defined by the formul{\ae} ${\mathfrak P} \coloneqq \sum_{\mbox{\bf \scriptsize s}, n \in {\mathbb N}} P_n$ and ${\mathfrak Q} \coloneqq \sum_{\mbox{\bf \scriptsize s}, n \in {\mathbb N}} Q_n$.  We will now provide some context around this assumption. 

\begin{lemma}
\label{rka:lem1}
Let $X$ be a reflexive Banach space and let $\{P_n\}_{n \in {\mathbb N}} \subset {\mathcal B}(X)$ be a countably infinite set of mutually annihilating projections on $X$.  Define ${\mathfrak P}_r = \sum_{n=1}^r P_n \in {\mathcal B}(X)$ for each $r \in {\mathbb N}$.  If there exists a real nonnegative constant $M_{\sbfx}$ for each $\bfx \in X$ such that $\lVert {\mathfrak P}_r \bfx \rVert \leq M_{\sbfx}$ for all $r \in {\mathbb N}$ then ${\mathfrak P} = \mbox{\rm {\bf s}\textendash lim}_{r \to \infty} {\mathfrak P}_r = \sum_{\mbox{\bf \scriptsize s}, n \in {\mathbb N}} P_n \in {\mathcal B}(X)$ is a projection. 
\end{lemma}

\textbf{Proof.}   For each $\bfx \in X$ there exists a real constant $M_{\sbfx}$ such that $\lVert {\mathfrak P}_r \bfx \rVert \leq M_{\sbfx}$ for all $r \in {\mathbb N}$.  The Uniform Boundedness Theorem \cite[p 68]{yos1} shows that there exists a real constant $M$ such that $\lVert {\mathfrak P}_r \| \leq M$ for all $r \in {\mathbb N}$.  Now define the closed subspaces $U = \overline{\mbox{span}}\{ P_n \bfx \mbox{ for all } \bfx \in X, n \in {\mathbb N} \}$ and $V = \{ \bfx \in X \mid P_n \bfx = \bfzero \mbox{ for all } n \in {\mathbb N}\}$.  If $\bfv \in V$ then ${\mathfrak P}_r \bfv = \bfzero$ and so $\lVert {\mathfrak P}_r \bfv \rVert = 0$ for all $r \in {\mathbb N}$.  If $\bfw \in \mbox{span}\{ P_n \bfx \mid \mbox{for all } \bfx \in X, n \in {\mathbb N} \}$\textemdash the algebraic span\textemdash then we can write $\bfw = \sum_{n=1}^m P_n \bfx_n$ for some $m \in {\mathbb N}$ and some finite collection $\{ \bfx_n\}_{n=1}^m \subset X$.  The mutually-annihilating property for the sequence $\{P_n\}_{n \in {\mathbb N}}$ means that $P_m P_n = \bigzero$ for $m \neq n$.  Therefore the sequence $\{ {\mathfrak P}_r \bfw \}_{r \in {\mathbb N}}$ becomes constant for $r \geq m$.  Indeed ${\mathfrak P}_r \bfw = \sum_{n=1}^m {\mathfrak P}_r P_n \bfx_n = \sum_{n=1}^m P_n \bfx_n = \bfw$ for all $r \geq m$.  Thus $\lVert {\mathfrak P}_r \bfw - \bfw \rVert \to 0$ as $r \to \infty$.  More generally suppose $\bfu \in U$.  For each $\epsilon > 0$ we can find $\bfw \in \mbox{span}\{ P_n \bfx \mid \mbox{for all } \bfx \in X, n \in {\mathbb N} \}$ with $\lVert \bfu - \bfw \rVert < \min \{\epsilon/3, \epsilon/(3M) \}$.  Now choose $r \in {\mathbb N}$ such that $\lVert {\mathfrak P}_r \bfw - \bfw \rVert < \epsilon/3$.  Therefore
\begin{equation*}
\lVert {\mathfrak P}_r \bfu - \bfu \rVert \leq \lVert {\mathfrak P}_r \bfu - {\mathfrak P}_r \bfw \rVert + \lVert {\mathfrak P}_r \bfw - \bfw \rVert + \lVert \bfw - \bfu \rVert < \epsilon.
\end{equation*}
Since $\epsilon > 0$ is arbitrary $\lVert {\mathfrak P}_r\bfu - \bfu \rVert \to 0$ as $r \to \infty$.  The space $X$ is reflexive and we argued earlier that there is some constant $M > 0$ such that $\lVert {\mathfrak P}_r \rVert \leq M$ for all $r \in {\mathbb N}$.  For every fixed $\bfx \in X$ the Eberlein-\v{S}mulian Theorem \cite[p 141\textendash 145]{yos1} shows that the bounded sequence $\{ {\mathfrak P}_r \bfx \}_{r \in {\mathbb N}} \subset U$ has a weakly convergent subsequence $\{ {\mathfrak P}_{r_s} \bfx \}_{r_s \in {\mathbb N}}$.  That is $\langle \bff, {\mathfrak P}_{r_s} \bfx \rangle \to \langle \bff, \bfu \rangle$ as $s \to \infty$ for all $\bff \in X^*$ and some $\bfu = \bfu_{\sbfx} \in X$.  We could write ${\mathfrak P}_{r_s} \bfx \stackrel{w}{\to} \bfu$ as $s \to \infty$ to indicate the weak convergence.  The subspace $U$ is a closed convex subspace and so Mazur's Theorem\footnote{Mazur's Theorem \cite[p 120]{yos1} shows that a convex set in a normed linear space is closed if and only if it is weakly closed.} shows that $U$ is weakly closed.  Hence $\bfu \in U$.  For $n \in {\mathbb N}$ we have $P_n \in {\mathcal B}(X)$ and so $\langle \bff, P_n {\mathfrak P}_{r_s} \bfx - P_n \bfu \rangle \to 0$ as $s \to \infty$.  For sufficiently large $s$ we have $r_s > n$ and so $P_n {\mathfrak P}_{r_s} \bfx = P_n \bfx$.  It follows that $\langle \bff, P_n (\bfx - \bfu) \rangle = 0$ for all $\bff \in X^*$ which implies $P_n (\bfx - \bfu) = \bfzero$.  Therefore $\bfv \coloneqq \bfx - \bfu \in V$.  Thus each $\bfx \in X$ can be written in the form $\bfx = \bfu + \bfv$ where $\bfu \in U$ and $\bfv \in V$.  Hence $\lVert {\mathfrak P}_r \bfx - \bfu \rVert \leq \lVert {\mathfrak P}_r \bfu - \bfu \rVert + \lVert {\mathfrak P}_r \bfv \rVert \to 0$ as $r \to \infty$.  If we define ${\mathfrak P} \bfx \coloneqq \bfu$ then it follows that $\lVert {\mathfrak P}_r \bfx - {\mathfrak P} \bfx \rVert \to 0$.  Since $\lVert {\mathfrak P}_r \rVert \leq M$ it is clear that $\lVert {\mathfrak P} \rVert \leq M$.  If $\lVert {\mathfrak P}_r \bfx_1 - \bfu_1 \rVert \to 0$ and $\lVert {\mathfrak P}_r \bfx_2 - \bfu_2 \rVert \to 0$ it follows that $\lVert {\mathfrak P}_r(\bfx_1 + \bfx_2) - (\bfu_1 + \bfu_2) \rVert \to 0$.  Therefore ${\mathfrak P}(\bfx_1 + \bfx_2) = {\mathfrak P}\bfx_1 + {\mathfrak P}\bfx_2$.  Similarly we have ${\mathfrak P}(\alpha \bfx) = \alpha {\mathfrak P}\bfx$ for all $\alpha \in {\mathbb C}$.  Thus ${\mathfrak P} \in {\mathcal B}(X)$.  We have shown that if $\bfx = \bfu + \bfv$ where $\bfu \in U$ and $\bfv \in V$ then ${\mathfrak P} \bfx = \bfu \in U$.  This implies that ${\mathfrak P}\bfu = \bfu$ and ${\mathfrak P}\bfv = \bfzero$.  Therefore ${\mathfrak P}^2 \bfx = {\mathfrak P} \bfu = \bfu = {\mathfrak P}\bfx$.  This shows that ${\mathfrak P}$ is a projection.  $\hfill \Box$

If $X$ is not necessarily reflexive we need a stronger hypothesis.

\begin{lemma}
\label{rka:lem2}
Let $X$ be a Banach space and let $\{P_n\}_{n \in {\mathbb N}} \subset {\mathcal B}(X)$ be a countably infinite set of mutually annihilating projections.  Define ${\mathfrak P}_r = \sum_{n=1}^r P_n \in {\mathcal B}(X)$ for each $r \in {\mathbb N}$.   If $\{{\mathfrak P}_r \bfx\}_{r \in {\mathbb N}}$ converges for all $x \in X$ then ${\mathfrak P} = \mbox{\rm {\bf s}\textendash lim}_{r \to \infty} {\mathfrak P}_r = \sum_{\mbox{\bf \scriptsize s}, n \in {\mathbb N}} P_n \in {\mathcal B}(X)$ is a projection.
\end{lemma}

\textbf{Proof.}  We have ${\mathfrak P}_{r}^{2} = \left(\sum _{n=1}^{r}P_{n}\right)\left(\sum _{m=1}^{r}P_{m}\right) = \sum _{n=1}^{r}P_{n}^{2} = \sum _{n=1}^{r}P_{n} = {\mathfrak P}_{r}$.  We are given that ${\mathfrak P}_r \bfx \to {\mathfrak P} \bfx$ as $r \to \infty$ for each $\bfx \in X$.  Therefore $\lVert {\mathfrak P}_r \bfx - {\mathfrak P} \bfx \rVert \to 0$ as $r \to \infty$.  Thus we can find  $M_{\sbfx} > 0$ such that $\lVert {\mathfrak P}_r \bfx \rVert \leq M_{\sbfx}$ for each $\bfx \in X$.  The Uniform Boundedness Theorem now shows there exists $M > 0$ such that $\lVert {\mathfrak P}_r \rVert \leq M$ for all $r \in {\mathbb N}$.  Hence $\lVert {\mathfrak P} \rVert \leq M$.  It follows that ${\mathfrak P}({\mathfrak P} \bfx) = {\mathfrak P}\left( \lim_{r \to \infty} {\mathfrak P}_r \bfx \right)  = \lim_{r \to \infty} {\mathfrak P} \left( {\mathfrak P}_r \bfx \right)$ {and} ${\mathfrak P}{\mathfrak P}_r \bfx = ( \sum_{\mbox{\bf \scriptsize s}, n \in {\mathbb N}} P_n ) ( \sum_{m=1}^r P_m ) \bfx = \sum_{n=1}^r P_n \bfx = {\mathfrak P}_r \bfx$ for all $r \in {\mathbb N}$.  Taking the limit as $r \to \infty$ gives ${\mathfrak P}^2 \bfx = {\mathfrak P} \bfx$ for all $\bfx \in X$.  Therefore ${\mathfrak P}^2 = {\mathfrak P}$.  Thus ${\mathfrak P} =  \mbox{{\bf s}\textendash lim}_{r \to \infty} {\mathfrak P}_r \in {\mathcal B}(X)$ is a projection.  We reiterate that each $\bfx \in X$ can be written in the form $\bfx = \bfu + \bfv$ where $\bfu \in U = \overline{\mbox{span}}\{ P_n \bfx \mid \mbox{for all } \bfx \in X, n \in {\mathbb N}\}$ and $V = \mbox{ker}({\mathfrak P}) = \{ \bfv \in X \mid P_n \bfv = \bfzero \mbox{ for all } n \in {\mathbb N} \} = \bigcap_{n \in {\mathbb N}} \ker (P_n)$.  $\hfill \Box$

\begin{lemma}
\label{rka:lem3}
If $X, Y$ are Banach spaces and there exists an invertible operator $F \in {\mathcal B}(X,Y)$ then $X$ is reflexive if and only if $Y$ is reflexive.
\end{lemma}

\textbf{Proof.}  The proof is elementary and is omitted.  {This result is relevant because $A_0 \in {\mathcal B}(X,Y)$ is invertible.}  $\hfill \Box$

\section{The main results}
\label{s:mr}

Let $X, Y$ be Banach spaces and suppose $A_0, A_1 \in {\mathcal B}(X,Y)$.  Assume that the spectral set $\sigma$ for $A(z)$ is a countably infinite collection of nonzero points $\{ \zeta_n \}_{n \in {\mathbb N}_\infty} \subset {\mathbb C}_\infty$ with $\zeta_m \neq \zeta_n$ when $m \neq n$ and $\zeta_n \to \zeta_\infty = \infty$ as $n \to \infty$.  Let $P_n \in {\mathcal B}(X)$ and $Q_n \in {\mathcal B}(Y)$ be the spectral projections corresponding to the isolated spectral point $\zeta_n$ for each $n \in {\mathbb N}$ and define ${\mathfrak P}_r = \sum_{n=1}^r P_n \in {\mathcal B}(X)$ and ${\mathfrak Q}_r = \sum_{n=1}^r Q_n \in {\mathcal B}(Y)$ for each $r \in {\mathbb N}$.

\begin{lemma}
\label{mr:lem1}
The sequence $\{ {\mathfrak P}_r \bfx \}_{r \in {\mathbb N}}$ converges to ${\mathfrak P} \bfx$ as $r \to \infty$ for all $\bfx \in X$ if and only if the sequence $\{ {\mathfrak Q}_r \bfy \}_{r \in {\mathbb N}}$ converges to ${\mathfrak Q} \bfy$ as $r \to \infty$ for all $\bfy \in Y$.
\end{lemma}

\textbf{Proof.}  We note that $0 \notin \sigma$.  Therefore $A_0^{-1} \in {\mathcal B}(Y,X)$ is well defined.  Assume ${\mathfrak P}_r \bfx \to {\mathfrak P} \bfx$ as $r \to \infty$ for all $\bfx \in X$.  Let $\bfy \in Y$ and define $\bfx = A_0^{-1} \bfy \in X$.  We know from the Laurent series representation for $R(z)$ at $\zeta_n \neq \infty$ that $A_0 = Q_nA_0P_n + Q_n^cA_0P_n^c$.  It follows that $Q_nA_0 = Q_nA_0P_n = A_0P_n$ and $Q_n^cA_0 = Q_n^cA_0P_n^c = A_0P_n^c$.  Therefore ${\mathfrak Q}_r \bfy = \sum_{n=1}^r Q_n \bfy = \sum_{n=1}^r Q_nA_0 \bfx = \sum_{n=1}^r A_0 P_n \bfx = A_0 \sum_{n=1}^r P_n \bfx = A_0 {\mathfrak P}_r \bfx \to A_0 {\mathfrak P} \bfx = A_0 {\mathfrak P} A_0^{-1} \bfy$.  Thus ${\mathfrak Q}_r \bfy \to {\mathfrak Q} \bfy$ as $r \to \infty$ for all $\bfy \in Y$ where ${\mathfrak Q} = A_0 {\mathfrak P} A_0^{-1}$.  Now assume ${\mathfrak Q}_r \bfy \to {\mathfrak Q} \bfy$ as $r \to \infty$ for all $\bfy \in Y$.  We note to begin that $Q_nA_0 = A_0P_n \Rightarrow P_nA_0^{-1} = A_0^{-1}Q_n$.  Let $\bfx \in X$ and define $\bfy = A_0 \bfx$.  We have ${\mathfrak P}_r \bfx = \sum_{n=1}^r P_n \bfx = \sum_{n=1}^r P_nA_0^{-1}\bfy = \sum_{n=1}^r A_0^{-1} Q_n \bfy = A_0^{-1} \sum_{n=1}^r Q_n \bfy = A_0^{-1} {\mathfrak Q}_r \bfy \to A_0^{-1} {\mathfrak Q} \bfy = A_0^{-1}{\mathfrak Q}A_0\bfx$.  It follows that ${\mathfrak P}_r \bfx \to {\mathfrak P} \bfx$ as $r \to \infty$ for all $\bfx \in X$ where ${\mathfrak P} = A_0^{-1}{\mathfrak Q}A_0$.  $\hfill \Box$

{
\begin{lemma}
\label{mr:lem2}
If ${\mathfrak P}_r \bfx \to {\mathfrak P} \bfx$ as $r \to \infty$ for all $\bfx \in X$ and ${\mathfrak Q}_r \bfy \to {\mathfrak Q} \bfy$ as $r \to \infty$ for all $\bfy \in Y$ then ${\mathfrak P} \in {\mathcal B}(X)$ and ${\mathfrak Q} \in {\mathcal B}(Y)$ are projections.
\end{lemma}}

\textbf{Proof.}  We recall from Lemma~\ref{mr:lem1} that ${\mathfrak P}_r \bfx \to {\mathfrak P} \bfx$ as $r \to \infty$ for all $\bfx \in X$ if and only if ${\mathfrak Q}_r \bfy \to {\mathfrak Q} \bfy$ as $r \to \infty$ for all $\bfy \in Y$.  Consider the sequence $\{ {\mathfrak P}_r\}_{r \in {\mathbb N}}$.  The Uniform Boundedness Theorem shows that there is a real constant $M > 0$ such that $\lVert {\mathfrak P}_r \rVert \leq M$ for all $r \in {\mathbb N}$.  The same argument used in the proof of Lemma~\ref{rka:lem1} now shows that ${\mathfrak P} =  \mbox{{\bf s}\textendash lim}_{r \to \infty} {\mathfrak P}_r \in {\mathcal B}(X)$ is a projection.  A similar argument shows that ${\mathfrak Q} =  \mbox{{\bf s}\textendash lim}_{r \to \infty} {\mathfrak Q}_r \in {\mathcal B}(Y)$ is also a projection.  $\hfill \Box$

The next result justifies an elementary closed form for the entire function $R_\infty(z)$ and finds an explicit formula for the associated Maclaurin series.

\begin{theorem}
\label{mr:thm1}
If ${\mathfrak P} \coloneqq \sum_{\mbox{\bf \scriptsize s},n \in {\mathbb N}} P_n \in {\mathcal B}(X)$ and ${\mathfrak Q} \coloneqq \sum_{\mbox{\bf \scriptsize s}, n \in {\mathbb N}} Q_n \in {\mathcal B}(Y)$ are well defined then

\begin{enumerate}[(i)]
\item the remnant projections are $P_\infty \coloneqq {\mathfrak P}^c \in {\mathcal B}(X)$ and $Q_\infty \coloneqq {\mathfrak Q}^c \in {\mathcal B}(Y)$;
\item the remnant subspaces are $X_\infty \coloneqq P_\infty(X)$ and $Y_\infty \coloneqq Q_\infty(Y)$; and
\item there exists an operator $R_{\infty,0} = P_\infty A_0^{-1} = A_0^{-1}Q_\infty = P_\infty A_0^{-1}Q_\infty \in {\mathcal B}(Y,X)$ such that the remnant resolvent $R_\infty(z)$ is represented by the Maclaurin series 
\begin{equation}
\label{mr:e1}
R_\infty(z) =  (I_X + zR_{\infty,0}A_1)^{-1} R_{\infty,0}  = \mbox{$\sum_{\ell \in -1+{\mathbb N}}$} z^\ell R_{\infty, \ell}
\end{equation}
for all $z \in {\mathbb C}$ where $R_{\infty,\ell} \coloneqq (-1)^\ell (R_{\infty,0}A_1)^\ell R_{\infty,0} \in {\mathcal B}(Y,X)$ for each $\ell \in -1+{\mathbb N}$.
\end{enumerate}
\end{theorem}

\textbf{Proof.}  For each $n \in {\mathbb N}$ the point $\zeta_n$ is an isolated singularity of $R(z)$.  Therefore we can represent $R(z)$ by a Laurent series in the form
\begin{equation*}
R(z) = \mbox{$\sum_{k \in {\mathbb N}}$} (z - \zeta_n)^{-k} R_{n,-k} + \mbox{$\sum_{\ell \in -1+{\mathbb N}}$} (z - \zeta_n)^{\ell} R_{n,\ell}
\end{equation*}
for all $z \in {\mathcal D}_{n, (0,r_n)}$ where $r_n = \min_{m \neq n} \lvert \zeta_m - \zeta_n \rvert$ and where $R_{n,j} \in {\mathcal B}(Y,X)$ for each $j \in {\mathbb Z}$.  The singular part of $R(z)$ at $z = \zeta_n$ is 
\begin{align*}
R_{n, \mbox{\scriptsize\textup{sg}}}(z) & = \mbox{$\sum_{k \in {\mathbb N}}$} (z - \zeta_n)^{-k} R_{n,-k} \\
& = \mbox{$\sum_{k \in {\mathbb N}}$} (z - \zeta_n)^{-k} (-1)^{k-1}(R_{n,-1}A_{n,0})^{k-1}R_{n,-1} \\
& = [ R_{n,-1}A_{n,0} + (z - \zeta_n)I_X]^{-1} R_{n,-1}
\end{align*}
for all $z \in {\mathcal D}_{n, (0, \infty)}$ where $A_{n,0} \coloneqq A_0 + \zeta_n A_1$.  The regular part $R(z)$  at $z = \zeta_n$ is 
\begin{align*}
R_{n, \mbox{\scriptsize\textup{rg}}}(z) & = \mbox{$\sum_{\ell \in -1+{\mathbb N}}$} (z - \zeta_n)^{\ell} R_{n,\ell} \\
& = \mbox{$\sum_{\ell \in -1+{\mathbb N}}$} (z - \zeta_n)^{\ell} (-1)^{\ell}(R_{n,0}A_1)^{\ell}R_{n,0} \\
& = [ I_X + (z - \zeta_n)R_{n,0}A_1]^{-1} R_{n,0}
\end{align*}
for all $z \in {\mathcal D}_{n, [0,r_n)}$.   Let $P_n \coloneqq R_{n,-1}A_1 \in {\mathcal B}(X)$ and $Q_n \coloneqq A_1R_{n,-1} \in {\mathcal B}(Y)$ denote the spectral projections at $\zeta_n$.  We have 
\begin{equation*}
R_{n, \mbox{\scriptsize\textup{sg}}}(z) = P_nR_{n, \mbox{\scriptsize\textup{sg}}}(z)Q_n = P_nR_{n, \mbox{\scriptsize\textup{sg}}}(z) = R_{n, \mbox{\scriptsize\textup{sg}}}(z)Q_n
\end{equation*}
and
\begin{equation*}
R_{n, \mbox{\scriptsize\textup{rg}}}(z) = P_n^cR_{n, \mbox{\scriptsize\textup{rg}}}(z)Q_n^c = P_n^cR_{n, \mbox{\scriptsize\textup{rg}}}(z) = R_{n, \mbox{\scriptsize\textup{rg}}}(z)Q_n^c.
\end{equation*}
It follows from $R(z) = R_{n, \mbox{\scriptsize\textup{sg}}}(z) + R_{n, \mbox{\scriptsize\textup{rg}}}(z)$ for $z \in {\mathcal D}_{n, (0,r_n)}$ that $P_nR(z) = R(z)Q_n = P_nR(z)Q_n = R_{n, \mbox{\scriptsize\textup{sg}}}(z)$ for $z \in {\mathcal D}_{n, (0,r_n)}$.  Therefore $P_nR(z) - R_{n, \mbox{\scriptsize\textup{sg}}}(z) \equiv R(z)Q_n - R_{n, \mbox{\scriptsize\textup{sg}}}(z) \equiv P_nR(z)Q_n - R_{n, \mbox{\scriptsize\textup{sg}}}(z) \equiv \bigzero$ for $z \in {\mathcal D}_{n, (0,r_n)}$.  It follows by analytic continuation that $P_nR(z) - R_{n, \mbox{\scriptsize\textup{sg}}}(z) \equiv R(z)Q_n - R_{n, \mbox{\scriptsize\textup{sg}}}(z) \equiv P_nR(z)Q_n - R_{n, \mbox{\scriptsize\textup{sg}}}(z)\equiv \bigzero$ for $z \in {\mathbb C} \setminus \sigma$.  Note that the displayed differences extend identically to zero on ${\mathbb C}$.  Now 
\begin{align*}
R(z) & = [P_n + P_n^c]R(z)[Q_n + Q_n^c] \\
& = P_nR(z)Q_n + P_n^c[R(z)Q_n] + [P_nR(z)]Q_n^c + P_n^cR(z)Q_n^c \\
& = P_nR(z)Q_n + P_n^c [P_nR(z)] + [R(z)Q_n]Q_n^c + P_n^cR(z)Q_n^c \\
& = P_nR(z)Q_n + P_n^cR(z)Q_n^c
\end{align*}
for all $z \notin \sigma$.  Specifically $R_{n, \mbox{\scriptsize\textup{sg}}}(z) = P_nR(z)Q_n$ is analytic for $z \neq \zeta_n$ and $P_n^cR(z)Q_n^c$ is analytic for $z \notin \sigma \setminus \{ \zeta_n \}$.  We will apply this procedure successively.  For $\zeta_1$ we have
\begin{equation*}
R(z) = P_1R(z)Q_1 + P_1^cR(z)Q_1^c
\end{equation*}
where $P_1R(z)Q_1$ is analytic for $z \notin \{\zeta_1\}$ and $P_1^cR(z)Q_1^c$ is analytic for $z \notin \sigma \setminus \{\zeta_1\}$.  Considering $\zeta_1, \zeta_2$ and substituting $R(z) = P_2R(z)Q_2 + P_2^cR(z)Q_2^c$ we obtain
\begin{align*}
R(z) & = P_1R(z)Q_1 + P_1^c[P_2R(z)Q_2 + P_2^cR(z)Q_2^c]Q_1^c \\
& = P_1R(z)Q_1 + P_2R(z)Q_2 + P_1^cP_2^cR(z)Q_2^cQ_1^c \\
& = P_1R(z)Q_1 + P_2R(z)Q_2 + {\mathfrak P}_2^cR(z){\mathfrak Q}_2^c
\end{align*}
where $\sum_{n=1}^2 P_nR(z)Q_n$ is analytic for $z \notin \{ \zeta_1,\zeta_2\}$ and ${\mathfrak P}_2^cR(z){\mathfrak Q}_2^c$ is analytic for $z \notin \sigma \setminus \{ \zeta_1,\zeta_2\}$.  In general, by considering the singularities at $\zeta_1,\zeta_2, \ldots , \zeta_r$, we have
\begin{align*}
R(z) & = \mbox{$\sum_{n=1}^r$} P_nR(z)Q_n + \left( \mbox{$\prod_{n=1}^r$} P_n^c \right) R(z) \left( \mbox{$\prod_{n=1}^r$} Q_n^c \right) \\
& = \mbox{$\sum_{n=1}^r$} P_nR(z)Q_n + {\mathfrak P}_r^c R(z) {\mathfrak Q}_r^c
\end{align*}
where $\sum_{n=1}^r P_nR(z)Q_n$ is analytic for $z \notin \{\zeta_1,\ldots,\zeta_r\}$ and ${\mathfrak P}_r^c R(z) {\mathfrak Q}_r ^c$ is analytic for $z \notin \sigma \setminus \{ \zeta_1,\ldots,\zeta_r\}$.  We know that ${\mathfrak P}_r^cR(z){\mathfrak Q}_r^c$ converges to ${\mathfrak P}^cR(z){\mathfrak Q}^c$ in the strong operator topology as $r \to \infty$.  It follows that $\sum_{n=1}^r P_nR(z)Q_n$ converges to $\sum_{\mbox{\bf \scriptsize s}, n \in {\mathbb N}} P_nR(z)Q_n$ in the strong operator topology as $r \to \infty$.  Thus we can write
\begin{equation*}
R(z) = \mbox{$\sum_{\mbox{\bf \scriptsize s}, n \in {\mathbb N}}$} P_nR(z)Q_n + {\mathfrak P}^cR(z){\mathfrak Q}^c
\end{equation*}
where $\sum_{\mbox{\bf \scriptsize s}, n \in {\mathbb N}} P_nR(z)Q_n$ is analytic for $z \notin \{ \zeta_n \}_{n \in {\mathbb N}}$ and ${\mathfrak P}^cR(z){\mathfrak Q}^c$ is analytic for $z \notin \sigma \setminus  \{ \zeta_n \}_{n \in {\mathbb N}} = \{ \zeta_\infty \} = \{ \infty \}$.  If we define $P_\infty = {\mathfrak P}^c \in {\mathcal B}(X)$ and $Q_\infty = {\mathfrak Q}^c \in {\mathcal B}(Y)$ then we can also define the remnant resolvent
\begin{equation*}
R_\infty(z)\! \coloneqq\! R(z) - \mbox{$\sum_{\mbox{\bf \scriptsize s}, n \in {\mathbb N}}$} R_{n, \mbox{\scriptsize\textup{sg}}}(z) = R(z) - \mbox{$\sum_{\mbox{\bf \scriptsize s}, n \in {\mathbb N}}$} P_nR(z)Q_n = {\mathfrak P}^c R(z) {\mathfrak Q}^c = P_\infty R(z)Q_\infty
\end{equation*}
for all $z \in {\mathbb C} \setminus \sigma$.  It follows that $P_\infty R(z) = R(z)Q_\infty = P_\infty R(z)Q_\infty$ and that $R_\infty(z)$ is analytic for all $z \notin \sigma$.  We also know that $P_\infty R(z)Q_\infty = P_\infty R_{n, \mbox{\scriptsize\textup{rg}}}(z)Q_\infty$ is analytic for all $z \in {\mathcal D}_{n,[0,r_n)}$.  Therefore $P_\infty R(z) Q_\infty$ extends holomorphically across $\zeta_n$ for all $n \in {\mathbb N}$.  Thus $R_\infty(z) = P_\infty R(z) Q_\infty$ extends to a function that is analytic for all $z \in {\mathbb C}$.  We can now write down the partition formula
\begin{equation}
\label{mr:e2}
R(z) = \mbox{$\sum_{\mbox{\bf \scriptsize s}, n \in {\mathbb N}_\infty}$} P_nR(z)Q_n = \mbox{$\sum_{\mbox{\bf \scriptsize s}, n \in {\mathbb N}_\infty}$} P_nR(z) = \mbox{$\sum_{\mbox{\bf \scriptsize s}, n \in {\mathbb N}_\infty}$} R(z)Q_n 
\end{equation}
for all $z \notin \sigma$.  

We use a similar process to partition the operators $A_0, A_1 \in {\mathcal B}(X,Y)$.  For each $i=0,1$ and each $n \in {\mathbb N}$ the formula for the Laurent series expansion of $R(z)$ at the isolated singularity $z = \zeta_n$ shows that $A_i = Q_nA_iP_n + Q_n^cA_iP_n^c$ for each $i = 0,1$.  It follows that $Q_nA_i = A_iP_n = Q_nA_iP_n$ for each $n \in {\mathbb N}$.  We now apply the basic partition successively to each isolated singularity.  For the singularity at $\zeta_1$ we have
\begin{equation*}
A_i = Q_1A_iP_1 + Q_1^cA_iP_1^c.
\end{equation*}
By considering the singularities at $\zeta_1, \zeta_2$ and substituting $A_i = Q_2A_iP_2 + Q_2^cA_iP_2^c$ we get
\begin{align*}
A_i & = Q_1A_iP_1 + Q_2A_iP_2 + Q_1^cQ_2^cA_iP_2^cP_1^c \\
& = Q_1A_iP_1 + Q_2A_iP_2 + {\mathfrak Q}_2^cA_i{\mathfrak P}_2^c.
\end{align*}
In general, by considering the singularities at $\zeta_1,\zeta_2, \ldots , \zeta_r$, we have
\begin{align*}
A_i & = \mbox{$\sum_{n=1}^r$} Q_nA_iP_n + \left( \mbox{$\prod_{n=1}^r$} Q_n^c \right) A_i \left( \mbox{$\prod_{n=1}^r$} P_n^c \right) \\
& = \mbox{$\sum_{n=1}^r$} Q_nA_iP_n + {\mathfrak Q}_r^c A_i {\mathfrak P}_r^c.
\end{align*}
Therefore $A_i \bfx = \sum_{n=1}^r Q_nA_iP_n \bfx + {\mathfrak Q}_r^c A_i {\mathfrak P}_r^c \bfx$ for each $i = 0,1$ and each $\bfx \in X$.  We know that ${\mathfrak Q}_r^cA_i{\mathfrak P}_r^c$ converges to ${\mathfrak Q}^cA_i{\mathfrak P}^c$ in the strong operator topology as $r \to \infty$.  It follows that $\sum_{n=1}^r Q_nA_iP_n$ converges to $\sum_{\mbox{\bf \scriptsize s}, n \in {\mathbb N}} Q_nA_iP_n$ in the strong operator topology as $r \to \infty$.  Hence we have
\begin{equation*}
A_i = \mbox{$\sum_{\mbox{\bf \scriptsize s}, n \in {\mathbb N}}$} Q_nA_iP_n + {\mathfrak Q}^c A_i\, {\mathfrak P}^c = \mbox{$\sum_{\mbox{\bf \scriptsize s}, n \in {\mathbb N}_\infty}$} Q_nA_iP_n
\end{equation*}
for all $z \in {\mathbb C}$ where we have written $P_\infty = {\mathfrak P}^c$ and $Q_\infty = {\mathfrak Q}^c$.  Multiplication on the right by $P_\infty$ and on the left by $Q_\infty$ shows that $A_i P_\infty = Q_\infty A_i = Q_\infty A_iP_\infty$ for each $i=0,1$.  We can now write
\begin{equation}
\label{mr:e3}
A_i = \mbox{$\sum_{\mbox{\bf \scriptsize s}, n \in {\mathbb N}_\infty}$} Q_nA_iP_n = \mbox{$\sum_{\mbox{\bf \scriptsize s}, n \in {\mathbb N}_\infty}$} A_iP_n = \mbox{$\sum_{\mbox{\bf \scriptsize s}, n \in {\mathbb N}_\infty}$} Q_nA_i 
\end{equation}
for each $i =0,1$.  The partition formula (\ref{mr:e3}) shows that
 \begin{equation}
\label{mr:e4}
A(z) = \mbox{$\sum_{\mbox{\bf \scriptsize s}, n \in {\mathbb N}_\infty}$} Q_nA(z)P_n = \mbox{$\sum_{\mbox{\bf \scriptsize s}, n \in {\mathbb N}_\infty}$} A(z)P_n = \mbox{$\sum_{\mbox{\bf \scriptsize s}, n \in {\mathbb N}_\infty}$} Q_nA(z)
\end{equation}
for all $z \in {\mathbb C}$.  The partition formula (\ref{mr:e3}) also shows that $A_i(X_m) \subset Y_m$ for all $m \in {\mathbb N}_\infty$.   Hence the restricted operator $A_i|_{X_m} \in {\mathcal B}(X_m,Y_m)$ is well defined.   

We wish to find the Maclaurin series for $R_\infty(z)$.  In the first place we have
\begin{equation}
\label{mr:e5}
R(z) = (A_0 + zA_1)^{-1} = \mbox{$\sum_{\ell \in -1+{\mathbb N}}$} (-1)^\ell z^\ell (A_0^{-1}A_1)^\ell A_0^{-1}
\end{equation}
for all $z \in {\mathbb C}$ with $|z| < r = \min_{n \in {\mathbb N}} |\zeta_n|$.  Therefore $R^{(\ell)}(0)/\ell ! = (-1)^\ell (A_0^{-1}A_1)^\ell A_0^{-1}$ for each $\ell \in -1+{\mathbb N}$.  In the second place we have
\begin{align}
\label{mr:e6}
\mbox{$\sum_{{\mbox{\bf \scriptsize s}},n \in {\mathbb N}}$} R_{n, \mbox{\scriptsize\textup{sg}}}(z) & = \mbox{$\sum_{{\mbox{\bf \scriptsize s}}, n \in {\mathbb N}}$} (R_{n,-1}A_{n,0}+(z - \zeta_n)I_X)^{-1}R_{n,-1} \nonumber \\
& = \mbox{$\sum_{{\mbox{\bf \scriptsize s}}, n \in {\mathbb N}}$} (-H_n + zI_X)^{-1}R_{n,-1} \nonumber \\
& = - \mbox{$\sum_{{\mbox{\bf \scriptsize s}}, n \in {\mathbb N}}$} \mbox{$\sum_{\ell \in -1+{\mathbb N}}$}\, z^\ell (H_n^{-1})^{\ell+1} R_{n,-1}
\end{align}
for all $z \in {\mathbb C}$ with $|z| < r$.  Therefore $\sum_{{\mbox{\bf \scriptsize s}}, n \in {\mathbb N}} R_{n, \mbox{\scriptsize\textup{sg}}}^{(\ell)}(0)/ \ell ! = - \sum_{{\mbox{\bf \scriptsize s}}, n \in {\mathbb N}} (H_n^{-1})^{\ell+1}R_{n,-1}$ for all $\ell \in -1+{\mathbb N}$.  The extended function $R_\infty(z)$ is analytic for all $z \in {\mathbb C}$.  If we write
\begin{equation}
\label{mr:e7}
R_\infty(z) = \mbox{$\sum_{\ell \in -1+{\mathbb N}}$}\, z^\ell R_{\infty,\ell}
\end{equation}
for all $z \in {\mathbb C}$ then $R_{\infty,\ell} = R_\infty^{(\ell)}(0)/ \ell !$ and we deduce from our previous calculations that 
\begin{equation}
\label{mr:e8}
R_{\infty,\ell} = (-1)^\ell (A_0^{-1}A_1)^\ell A_0^{-1} + \mbox{$\sum_{{\mbox{\bf \scriptsize s}}, n \in {\mathbb N}}$} (H_n^{-1})^{\ell+1}R_{n,-1}
\end{equation}
for each $\ell \in -1+{\mathbb N}$.  In particular $R_{\infty,0} = A_0^{-1} + \sum_{{\mbox{\bf \scriptsize s}}, n \in {\mathbb N}} H_n^{-1}R_{n,-1}$.  It follows from (\ref{nmb:e4}) that $H_n^{-1}R_{n,-1} = - P_nA_0^{-1} = - R_{n,-1}(A_1A_0^{-1})$.  Recursive application of this relationship shows that $(H_n^{-1})^{\ell+1}R_{n,-1} = (-1)^{\ell+1}R_{n,-1} (A_1A_0^{-1})^{\ell+1} = (-1)^{\ell+1}P_n(A_0^{-1}A_1)^\ell A_0^{-1}$ for each $\ell \in -1 +{\mathbb N}$.  Therefore
\begin{align}
\label{mr:e9}
R_{\infty,\ell} & = (-1)^\ell \left[ (A_0^{-1}A_1)^\ell A_0^{-1} - \mbox{$\sum_{\mbox{\bf \scriptsize s}, n \in {\mathbb N}}$} P_n(A_0^{-1}A_1)^\ell A_0^{-1} \right] \nonumber \\
& = (-1)^\ell \left[ I - \mbox{$\sum_{\mbox{\bf \scriptsize s}, n \in {\mathbb N}}$} P_n \right] (A_0^{-1}A_1)^\ell A_0^{-1} \nonumber \\
& = (-1)^\ell P_\infty (A_0^{-1}A_1)^\ell A_0^{-1}
\end{align}
for all $\ell \in -1+{\mathbb N}$.  We can derive (\ref{mr:e9}) directly by recalling that $R_\infty(z) = P_\infty R(z) \Leftrightarrow R_\infty(z)A(z) = P_\infty$ for all $z \in {\mathbb C}$ with $|z| < r$.  Differentiation now shows that $R_\infty^{(\ell)}(z)A(z) + \ell \cdot R_\infty^{(\ell-1)}(z)A_1 = \bigzero$.  Thus $R_\infty^{(\ell)}(0) = (-1) \ell \cdot R_\infty^{(\ell-1)}(0) A_1A_0^{-1}$ for all $\ell \in {\mathbb N}$.  The desired result (\ref{mr:e9}) now follows by induction.  Setting $\ell = 0$ gives $R_{\infty,0} = P_\infty A_0^{-1} \Leftrightarrow R_{\infty,0}A_0 = P_\infty$.  We already know that $A_0 P_\infty = Q_\infty A_0 = Q_\infty A_0P_\infty$.  Therefore $P_\infty A_0^{-1} = A_0^{-1}Q_\infty = P_\infty A_0^{-1} Q_\infty$.  It follows that
\begin{equation*}
P_\infty (A_0^{-1}A_1) = (P_\infty A_0^{-1})A_1 = (A_0^{-1}Q_\infty) A_1 = A_0^{-1}(Q_\infty A_1) = A_0^{-1}(A_1 P_\infty) = (A_0^{-1}A_1) P_\infty
\end{equation*}
Thus we have
\begin{equation}
\label{mr:e10}
P_\infty (A_0^{-1}A_1) = (A_0^{-1}A_1) P_\infty = P_\infty (A_0^{-1}A_1) P_\infty.
\end{equation}
An elementary inductive argument now shows that
\begin{equation}
\label{mr:e11}
P_\infty (A_0^{-1}A_1)^\ell = (A_0^{-1}A_1)^\ell P_\infty = P_\infty (A_0^{-1}A_1)^\ell P_\infty
\end{equation}
for all $\ell \in -1+{\mathbb N}$.  An alternative version of this inductive argument begins by observing that
\begin{equation*}
R_{\infty,0}A_1 = P_\infty (A_0^{-1}A_1) = (A_0^{-1}A_1) P_\infty = P_\infty (A_0^{-1}A_1) P_\infty
\end{equation*}
and concludes that 
\begin{equation*}
(R_{\infty,0}A_1)^\ell = P_\infty (A_0^{-1}A_1)^\ell = (A_0^{-1}A_1)^\ell P_\infty = P_\infty (A_0^{-1}A_1)^\ell P_\infty
\end{equation*}
for all $\ell \in {\mathbb N}$.  Hence we have
\begin{align}
R_{\infty,\ell} = (-1)^\ell P_\infty (A_0^{-1}A_1)^\ell A_0^{-1} = (-1)^\ell (A_0^{-1}A_1)^\ell P_\infty A_0^{-1} \nonumber \\
= (-1)^\ell (A_0^{-1}A_1)^\ell P_\infty R_{\infty,0} & = (-1)^\ell (R_{\infty,0}A_1)^\ell R_{\infty,0}
\end{align}
for all $\ell \in -1 + {\mathbb N}$.  Note that $R_{\infty,0} = P_\infty A_0^{-1} \Rightarrow P_\infty R_{\infty,0} = R_{\infty,0}$.  Finally we observe that
\begin{equation}
R_\infty(z) = \mbox{$\sum_{\ell \in -1+{\mathbb N}}$}\, (-1)^\ell z^\ell (R_{\infty,0}A_1)^\ell R_{\infty,0} = (I_X + zR_{\infty,0}A_1)^{-1}R_{\infty,0}
\end{equation}
for all $z \in {\mathbb C}$.   The remnant resolvent is represented entirely by a series of nonnegative powers.  If $R_{\infty,\ell} \neq \bigzero$ for some $\ell \in {\mathbb N}$ then $R_\infty(z)$ has an isolated singularity at $\infty$.  In any case we call this series the singular part of $R_\infty(z)$ at infinity and we define $R_{\infty, \mbox{\scriptsize\textup{sg}}}(z) \coloneqq R_\infty(z)$ for all $z \in {\mathbb C}$.   $\hfill \Box$

\begin{corollary}
\label{mr:cor2}
If ${\mathfrak P} \coloneqq \sum_{\mbox{\bf \scriptsize s}, n \in {\mathbb N}} P_n \in {\mathcal B}(X)$ and ${\mathfrak Q} \coloneqq \sum_{\mbox{\bf \scriptsize s}, n \in {\mathbb N}} Q_n \in {\mathcal B}(Y)$ are well defined then
\begin{equation}
\label{mr:e12}
R(z) = \mbox{$\sum_{\mbox{\bf \scriptsize s}, n \in {\mathbb N}_\infty}$} R_{n,\mbox{\scriptsize\textup{sg}}}(z)
\end{equation}
for all $z \in {\mathbb C} \setminus \sigma$ where $R_{n,\mbox{\scriptsize\textup{sg}}}(z) = [R_{n,-1}A_{n,0} + (z - \zeta_n)I_X]^{-1}R_{n,-1}$ and we have used the notation $A_{n,0} = A_0 + \zeta_n A_1$ for each $n \in {\mathbb N}$ and $R_{\infty,\mbox{\scriptsize\textup{sg}}}(z) = (I_X + zR_{\infty,0}A_1)^{-1}R_{\infty,0}$. 
\end{corollary}

\textbf{Proof.}  The proof follows from Theorem~\ref{mr:thm1} and the known formul{\ae} when $n \in {\mathbb N}$ for the singular part of the resolvent $R_{n, \mbox{\scriptsize\textup{sg}}}(z)$ at the isolated singularity $\zeta_n$.   $\hfill \Box$

\begin{theorem}
\label{mr:thm2}
The flow components $\bfx_n = \{ \bfx_{n,t} \}_{t \in {\mathbb Z}}$ associated with the singularity at $\zeta_n$ can be defined as follows.  Choose $t_0 \in {\mathbb Z}$.
  
\begin{enumerate}[(i)]

\item If $\lvert \zeta_n \rvert \in (1, \infty)$ each $\bfc_{n, t_0, -\infty} \in X_n$ defines a unique forward flow solution given by
\begin{equation}
\label{mr:e13}
\bfx_{n,t} = \mbox{$\sum_{k \in {\mathbb N}}$} (-1)^k R_{n,-k}\, {\bnab_{\zeta_n}}^{-k} \bveps_{n,t} + {H_n}^{-(t-t_0)} \bfc_{n,t_0,-\infty} \in X_n
\end{equation}
for all $t \in {\mathbb Z}$ where $\bfc_{n,t_0,-\infty} = \lim_{r \rightarrow \infty} {H_n}^{-r-t_0} \bfx_{n,-r}$ represents a geometrically weighted boundary value from the far distant past.  The flow is subexponential if and only if $\bfc_{n, t_0, -\infty} = \bfzero$.
	
\item If $\lvert \zeta_n \rvert \in (0,1)$ each $\bfc_{n, t_0, \infty} \in X_n$ defines a unique backward flow solution given by
\begin{equation}
\label{mr:e14}
\bfx_{n,t} = \mbox{$\sum_{k \in {\mathbb N}}$} (-1)^k R_{n,-k}\, {\bDelta_{\zeta_n}}^{-k} \bveps_{n,t+k} + {H_n}^{-(t-t_0)} \bfc_{n,t_0,\infty} \in X_n
\end{equation}
for all $t \in {\mathbb Z}$ where $\bfc_{n, t_0, \infty} = \lim_{r \rightarrow \infty} {H_n}^{r - t_0} \bfx_{n, r}$ represents a geometrically weighted boundary value from the far distant future.  The flow is subexponential if and only if $\bfc_{n, t_0, \infty} = \bfzero$.
	
\item If $\lvert \zeta_n \rvert = 1$ each $\bfc_{n,t_0} = \bfx_{n,t_0} \in X_n$ defines a unique outward flow solution given by
\begin{equation}
\label{mr:e15}
\bfx_{n,t} = \left\{ \begin{array}{ll}
\mbox{$\sum_{k \in {\mathbb N}}$} (-1)^k R_{n,-k}\, {\bnab_{\zeta_n}}^{-k} \bveps_{n,t_0^+,t} + {H_n}^{-(t-t_0)} \bfc_{n,t_0} \in X_n & \mbox{ for } t \in t_0 + {\mathbb N} \\
\mbox{$\sum_{k \in {\mathbb N}}$} (-1)^k R_{n,-k}\, {\bDelta_{\zeta_n}}^{-k} \bveps_{n,t_0^-,t+k} + {H_n}^{(t_0-t)} \bfc_{n,t_0} \in X_n & \mbox{ for } t \in t_0 - {\mathbb N} \end{array} \right.
\end{equation}
where $\bfx_{n,t_0}$ is the initial value.  The flow is always subexponential.   We note that ${\bnab_{\zeta_n}}^{-k} \bveps_{n,t_0^+,t} = \bfzero$ if $t \in t_0 - {\mathbb N}$ and ${\bDelta_{\zeta_n}}^{-k} \bveps_{n,t_0^-,t+k} = \bfzero$ if $t + k \in t_0+{\mathbb N}$.

\item  For the singularity at $\zeta_\infty = \infty$ the projected equation $(\ref{int:e3})$ takes the form $\bfx_{\infty,t} = R_{\infty,0}\bveps_{\infty,t} - G_\infty \bfx_{\infty,t-1}$ where $G_\infty = (R_{\infty,0}A_1)$.  The recursion propagates naturally in the forward direction and thereby leads directly to a uniquely defined flow for $t \in t_0 + {\mathbb N} = \{ t \in {\mathbb Z} \mid t > t_0\}$ downstream from the observed value at time $t_0$.  Recovery of a compatible flow for $t \in t_0 - {\mathbb N} = \{ t \in {\mathbb Z} \mid t < t_0\}$ upstream from the observed value at time $t_0$ requires coordinated generation of successive preimages under $G_\infty$.  Each $\bfc_{\infty,t_0,-\infty} = \lim_{r \rightarrow \infty} (-1)^{r+t_0} G_\infty^{r+t_0} \bfx_{\infty,-r} \in {\mathcal C}_{G_\infty}(X_\infty)$ represents a compatible geometrically weighted boundary value from the far distant past and defines a unique forward flow for $t \in t_0 -1 + {\mathbb N} = \{ t \in {\mathbb Z} \mid t \geq t_0\}$ with
\begin{equation}
\label{mr:e16}
\bfx_{\infty,t} = \mbox{$\sum_{\ell \in -1+{\mathbb N}}$} (-1)^\ell G_\infty^\ell R_{\infty,0} \bveps_{\infty,t-\ell} + (-1)^{\,t-t_0} G_\infty^{t-t_0} \bfc_{\infty, t_0, -\infty} \in X_\infty.
\end{equation}
If the restricted propagating operator $G_\infty\vert_{{\mathcal C}_{G_\infty}(X_\infty)}$ is injective then $\bfx_{\infty,t}$ is uniquely determined by $(\ref{mr:e16})$ for all $t \in {\mathbb Z}$ and the flow is subexponential if and only if $\bfc_{\infty, t_0, -\infty} = \bfzero$.  If $G_\infty\vert_{{\mathcal C}_{G_\infty}(X_\infty)}$ is not injective $(\ref{mr:e16})$ is no longer a valid solution when $t \in t_0 - {\mathbb N} = \{ t \in {\mathbb Z} \mid t < t_0\}$ but rather provides a framework within which a valid solution can be constructed.  The flow is no longer uniquely defined and a compatible upstream flow must be found by constructing a suitable complementary solution $(\bfx_C)_{\infty,t} = \bfu_{t_0-t}$ for $t \in t_0 - {\mathbb N}$ defined by setting $\bfu_0 = \bfc_{\infty,t_0,-\infty}$ and then choosing $\{ \bfu_p \}_{p \in {\mathbb N}}$ with $(-1)G_\infty \bfu_p = \bfu_{p-1}$ for all $p \in {\mathbb N}$.  The propagating operator $G_\infty$ is quasinilpotent and hence is not invertible.
\end{enumerate} 
\end{theorem}

\textbf{Proof.}  For (i)\textendash(iii) we refer readers to the corresponding results in \cite{how2}.  For part (iv) we note that the proof below is technically new but in concept is structurally identical to the corresponding proof in \cite{how2} for an isolated singularity of $R(z)$ at infinity.  The main point of difference is that the singularity of $R(z)$ at $\zeta_\infty = \infty$ is no longer an isolated singularity.  Thus the proof now depends on the existence of the remnant projections $P_\infty = {\mathfrak P}^c$ and $Q_\infty = {\mathfrak Q}^c$ and on the properties of these two projections.  To begin we define the natural components $\bfx_\infty = P_\infty \bfx \in X_\infty^{\mathbb Z}$ for the time series and $\bveps_\infty = Q_\infty \bveps \in Y_\infty^{\mathbb Z}$ for the innovation series by setting $\bfx_{\infty,t} = P_\infty \bfx_t$ and $\bveps_{\infty,t} = Q_\infty \bveps_t$ for all $t \in {\mathbb Z}$.

Suppose $\bfx_t$ satisfies $A_0 \bfx_t + A_1 \bfx_{t-1} = \bveps_t$ for all $t \in {\mathbb Z}$.  Multiplying both sides on the left by $Q_\infty$ gives $Q_\infty A_0 \bfx_t + Q_\infty A_1 \bfx_{t-1} = Q_\infty \bveps_t$ for all $t \in {\mathbb Z}$.  We showed earlier in the proof of Theorem~\ref{mr:thm1} that $Q_\infty A_i = A_iP_\infty$ for each $i=0,1$.  Therefore the projected equation of motion becomes
\begin{equation}
\label{mr:e17}
A_0P_\infty \bfx_t + A_1P_\infty \bfx_{t-1} = Q_\infty \bveps_t
\end{equation}
for all $t \in {\mathbb Z}$.  Multiplying on the left by $A_0^{-1}$ and rearranging the terms gives
\begin{equation}
\label{mr:e18}
\bfx_{\infty,t} = A_0^{-1}\bveps_{\infty,t} - A_0^{-1}A_1 \bfx_{\infty,t-1}
\end{equation}
for all $t \in {\mathbb Z}$.  Repeated application of the recursion shows that
\begin{equation}
\label{mr:e19}
\bfx_{\infty,t} = \mbox{$\sum_{\ell=0}^{t+r-1}$} (-1)^\ell (A_0^{-1}A_1)^\ell A_0^{-1} \bveps_{\infty,t-\ell} + (-1)^{t+r} (A_0^{-1}A_1)^{t+r} \bfx_{\infty,-r}
\end{equation}
for all $t+r \in -1+{\mathbb N}$ and $t \in {\mathbb Z}$.   We know that $(A_0^{-1}A_1)^\ell A_0^{-1}Q_\infty = (R_{\infty,0}A_1)^\ell R_{\infty,0}$ for $\ell \in -1+{\mathbb N}$.  A similar argument shows that $(A_0^{-1}A_1)^{t+r}P_\infty = (R_{\infty,0}A_1)^{t+r}P_\infty$ for $t+r \in -1+{\mathbb N}$.  Therefore we can rewrite (\ref{mr:e19}) in the form
\begin{equation}
\label{mr:e20}
\bfx_{\infty,t} = \mbox{$\sum_{\ell=0}^{t+r-1}$} (-1)^\ell (R_{\infty,0}A_1)^\ell R_{\infty,0} \bveps_{\infty,t-\ell} + (-1)^{t+r} (R_{\infty,0}A_1)^{t+r} \bfx_{\infty,-r}
\end{equation}
for all $t+r \in -1+{\mathbb N}$ and all $t \in {\mathbb Z}$.  The operator $(R_{\infty,0}A_1)$ is quasinilpotent and so for each $\delta \in (0,1)$ we can find $c_\delta > 0$ such that
\begin{equation*}
\lVert (R_{\infty,0}A_1)^\ell \rVert \leq c_\delta \delta^\ell
\end{equation*}
for all $\ell \in -1+ {\mathbb N}$.  If $\bveps$ is subexponential it follows that $\sum_{\ell=0}^{t+r-1} (-1)^\ell (R_{\infty,0}A_1)^{\ell}R_{\infty,0} \bveps_{\infty,t-\ell}$ converges absolutely as $r \to \infty$ and so $\bfc_{\infty,t,-\infty} = \lim_{r \to \infty} (-1)^{t+r} (R_{\infty,0}A_1)^{t+r} \bfx_{\infty,-r} \in X_\infty$ is well defined for all $t \in {\mathbb Z}$.  Thus we may write
\begin{equation*}
\bfx_{\infty,t} = \mbox{$\sum_{\ell \in -1+{\mathbb N}}$} (-1)^\ell (R_{\infty,0}A_1)^{\ell}R_{\infty,0} \bveps_{\infty,t-\ell} + \bfc_{\infty,t,-\infty}
\end{equation*}
for all $t \in {\mathbb Z}$.  This formula is not a solution because $\bfc_{\infty,t,-\infty}$ depends on $t$.  To obtain a solution we proceed as follows.  Suppose $\bfx_{\infty,t_0}$ is an observed value at some nominal time $t_0$.  If we set $t = t_0$ then $\bfc_{\infty,t_0,-\infty} = \lim_{r \to \infty} (-1)^{t_0+r} (R_{\infty,0}A_1)^{t_0+r} \bfx_{\infty,-r}$ and so $\bfc_{\infty,t,-\infty} = (-1)^{t-t_0} (R_{\infty,0}A_1)^{t-t_0} \bfc_{\infty,t_0,-\infty}$ when $t \in t_0 -1 + {\mathbb N}$.  The reason for the restriction on the value of $t$ is that the operator $(R_{\infty,0}A_1) \in {\mathcal B}(X_\infty)$ is not invertible.  Thus $(R_{\infty,0}A_1)^{t-t_0}$ is not well defined for $t \in t_0 - {\mathbb N}$.  Nevertheless the forward flow is uniquely defined for all $t \in t_0 - 1 + {\mathbb N}$ by the expression
\begin{equation}
\label{mr:e21}
\bfx_{\infty,t} = \mbox{$\sum_{\ell \in -1+{\mathbb N}}$} R_{\infty,\ell} \bveps_{\infty,t-\ell} + (-1)^{t-t_0} G_\infty^{t-t_0} \bfc_{\infty,t_0,-\infty}
\end{equation}
where $R_{\infty,\ell} \coloneqq (-1)^{\ell}(R_{\infty,0}A_1)^{\ell}R_{\infty,0}$ for each $\ell \in -1+{\mathbb N}$ and $G_\infty \coloneqq R_{\infty,0}A_1$.   The formula (\ref{mr:e21}) does provide a solution in the region $t \in t_0 -1 + {\mathbb N}$ because $\bfc_{\infty,t_0,-\infty} \in X_\infty$ is a true constant that does not depend on the variable $t$.  The relationship
\begin{equation}
\label{mr:e22}
\bfx_{\infty,t_0} = \mbox{$\sum_{\ell \in -1+{\mathbb N}}$} R_{\infty,\ell} \bveps_{\infty,t_0-\ell} + \bfc_{\infty,t_0,-\infty}
\end{equation}
shows there is a one-to-one correspondence between the observed value $\bfx_{\infty,t_0}$ and the value $\bfc_{\infty,t_0,-\infty}$.  However the restriction $\bfc_{\infty,t_0,-\infty} \in X_\infty$ is not sufficient to guarantee a realistic solution.  A realistic solution must allow a compatible upstream flow $\bfx_{\infty,t}$ when $t \in t_0 - {\mathbb N}$.  The algebraic core of $G_\infty\vert_{X_\infty} \in {\mathcal B}(X_\infty)$ is given by  
\begin{equation*}
{\mathcal C}_{G_\infty}(X_\infty) = \{ \bfu_0 \in X_\infty \mid \exists\ \bfu_p \in X_\infty \mbox{ with } G_\infty \bfu_p = \bfu_{p-1} \mbox{ for all } p \in {\mathbb N} \}.
\end{equation*}	 
If $\bfc_{\infty,t_0,-\infty} \in C = {\mathcal C}_{G_\infty}(X_\infty)$ there exists $\{ \bfu_p \}_{p \in -1+{\mathbb N}} \subset C$ with $\bfu_0 = \bfc_{\infty,t_0,-\infty}$ and $(-1)G_\infty \bfu_p = \bfu_{p-1}$ for all $p \in {\mathbb N}$.  Thus the set $(-1)^{t-t_0}G_\infty^{t-t_0}\bfc_{\infty,t_0,-\infty}$ is non-empty for all $t \in t_0 - {\mathbb N}$.  Hence (\ref{mr:e21}) is satisfied by at least one compatible upstream flow.  If $G_\infty\vert_C$ is injective and $\bfc_{\infty,t_0,-\infty} \in C$ then (\ref{mr:e21}) defines a unique upstream flow.  Now suppose $\bveps$ is subexponential.  If $G_\infty\vert_C$ is injective and $\bfc_{\infty,t_0,-\infty} = \bfzero$ then $\bfx_{\infty} = (\bfx_P)_\infty$ is subexponential too.  If $\bfc_{\infty,t_0,-\infty} \in C$ and $\bfc_{\infty,t_0,-\infty} \neq \bfzero$ then $\| \bfc_{\infty,t_0-p,-\infty}\|^{1/p} \geq \| \bfc_{\infty,t_0,-\infty}\|^{1/p}/\| G_\infty^p\|^{1/p} \to \infty$ as $p \to \infty$ because the operator $G_\infty$ is quasinilpotent.  Therefore the remnant series $\bfx_\infty$ is not subexponential.  If $G_\infty\vert_C$ is injective we conclude that $\bfx_\infty$ is subexponential if and only if $\bfc_{\infty,t_0,-\infty} = \bfzero$. 

The particular cumulation $(\bfx_P)_{\infty,t} = \sum_{\ell \in -1+{\mathbb N}} R_{\infty,\ell} \bveps_{\infty,t-\ell}$ provides a uniquely defined subexponential two-sided solution to the remnant equation even if the operator  $G_\infty\vert_C$ is not injective.  A zero boundary value at the nominated time does not by itself rule out a nonzero upstream branch but imposing subexponential growth does.  Indeed, if a homogeneous two-sided solution $\bfh = (\bfx_C)_\infty$ is nonzero, choose $s$ with $\bfh_s \neq \bfzero$. Since $\bfh_s=(-G_\infty)^p \bfh_{s-p}\), quasinilpotence implies $\|\bfh_{s-p}\|^{1/p} \geq \|\bfh_s\|^{1/p}/\|G_\infty^p\|^{1/p} \to \infty$ as $p \to \infty$ so $\bfh$ cannot be subexponential.  $\hfill \Box$

\section{A standard example}
\label{s:se}

We consider a standard example where $A_0=I \in {\mathcal B}(X)$ and $A_1 \in {\mathcal B}(X)$ is compact.

\begin{example}
\label{ex:3}

{\rm Let $L^2([0,1])$ be the Hilbert space of all complex-valued square-integrable functions $\bff:[0,1] \rightarrow {\mathbb C}$ with scalar product $\langle \bff, \bfg \rangle = \int_{[0,1]} \bff(u) \overline{\bfg}(u) du$ where $\bar{\bfg}$ denotes the complex conjugate of $\bfg$.  Let $V \in {\mathcal B}(L^2([0,1]))$ be the Volterra integral operator \cite{sha1} defined by
\begin{equation*}
[V \bff](v) = \mbox{$\int_{[0,v]}$} \bff(u) du
\end{equation*}
for all $v \in [0,1]$.  The adjoint operator $V^* \in {\mathcal B}(L^2([0,1]))$ is defined by
\begin{equation*}
[V^* \bfg](w) = \mbox{$\int_{[w,1]}$} \bfg(v) dv
\end{equation*}
for all $w \in [0,1]$.  Therefore $V^*V \in {\mathcal B}(L^2([0,1]))$ is given by
\begin{equation}
\label{se:e1}
[V^*V \bff](w) = \mbox{$\int_{[w,1]}$} \left[ \mbox{$\int_{[0,v]}$} \bff(u) du \right] dv
\end{equation}
for all $w \in [0,1]$.  The operator $T = V^*V$ is self-adjoint, compact and positive definite.  Hence $\sigma(T)$ contains at most a countable collection of points on the non-negative real axis with no point of accumulation except possibly zero and each nonzero $\eta \in \sigma$ is an eigenvalue with finite multiplicity.  To find the eigenvalues we must solve the equation
\begin{equation}
\label{se:e2}
\mbox{$\int_{[w,1]}$} \left[ \mbox{$\int_{[0,v]}$} \bff(u) du \right] dv = \eta \bff(w)
\end{equation}
for some $\eta \in {\mathbb C}$.  Differentiation of (\ref{se:e2}) shows that
\begin{equation*}
- \bff(w) = \eta \bff^{\, \prime \prime}(w)
\end{equation*}
for all $w \in [0,1]$.  If $\eta = 0$ then $\bff(w) = 0$ for all $w \in [0,1]$.  Therefore $\bff = \bfzero$.  If $\eta \neq 0$ then $\bff(w) = p \cos(\eta^{-1/2}w) + q \sin(\eta^{-1/2}w)$ for all $w \in [0,1]$.  Substitution in (\ref{se:e2}) gives
\begin{equation*}
- p \eta \cos(\eta^{-1/2}) - q \eta \sin(\eta^{-1/2}) + q \eta^{1/2}(1 - w) = 0
\end{equation*}
for all $w \in [0,1]$ and so $q = 0$ and $\cos(\eta^{-1/2}) = 0$.  Therefore each $\eta_n = 4 (2n-1)^{-2} \pi^{-2}$ for $n \in {\mathbb N}$ is an eigenvalue for $T$ and $\bff_n(w) = 2^{1/2}\cos((2n-1)\pi w/2)$ for all $w \in [0,1]$ is the corresponding unit eigenvector.   Note that $\bff_n(1) = 0$ and $\bff_n^{\, \prime}(0) = 0$ for all $n \in {\mathbb N}$.  If we define $S = L^2([0,1])$ then $T = V^*V \in {\mathcal B}(S)$.  Since $\sum_{n \in {\mathbb N}} \eta_n = 2^{-1}$ it follows that $T$ is a trace class operator.   If we define $\eta_0 = \lim_{n \to \infty} \eta_n = 0$ then the spectral set for $T$ is $\sigma(T) = \{\eta_n\}_{n \in -1 + {\mathbb N}}$.  Although $\eta_0 \in \sigma(T)$ we have already shown that $\eta_0 = 0$ is not an eigenvalue for $T$.

Let $X=Y=S$ and define $A_0 = I \in {\mathcal B}(S)$ and $A_1 = -T \in {\mathcal B}(S)$ and consider the autoregressive time series $\bfx = \{ \bfx_t \}_{t \in {\mathbb Z}}$ defined by (\ref{int:e1}).  The vectors $\bfx_t = \bfx_t(u) \in {\mathbb C}$ and $\bveps_t = \bveps_t(u)$ for each $t \in {\mathbb Z}$ and all $u \in [0,1]$ are simply complex valued functions on the unit interval.   The spectral set is $\sigma = \sigma(A) = \{ \zeta_n \}_{n \in {\mathbb N}_\infty}$ where $\zeta_n = \eta_n^{-1}$ for $n \in {\mathbb N}$ and $\zeta_\infty = \infty = 0^{-1} = \eta_0^{-1}$.  The characteristic function is $A(z) = (I - zT)$ and the resolvent is $R(z) = (I - zT)^{-1}$.  We have $1 < \zeta_n = (2n-1)^2 \pi^2/4 \uparrow \infty$ as $n \uparrow \infty$.  Therefore all of the natural components are represented as forward flows.  The simplest way to explain the details is to represent the time series $\bfx_t$ and the innovation series $\bveps_t$ as Fourier series for each $t \in {\mathbb Z}$.  Thus we write
\begin{equation}
\label{se:e3}
\bfx_t(u) \sim \mbox{$\sum_{n \in {\mathbb N}}$}\, x_{n,t} \bff_n(u) \quad \mbox{and} \quad \bveps_t(u) \sim \mbox{$\sum_{n \in {\mathbb N}}$}\, \varepsilon_{n,t} \bff_n(u)
\end{equation}
where $x_{n,t} = \int_0^1 \bfx_t(u)\bff_n(u)du \in {\mathbb C}$ and $\varepsilon_{n,t} = \int_0^1 \bveps_t(u)\bff_n(u)du \in {\mathbb C}$ for each $n \in {\mathbb N}$ and $t \in {\mathbb Z}$.  In terms of the basis $\{ \bff_n \}_{n \in {\mathbb N}}$ we have the infinite matrix representations
\begin{equation}
\label{se:e4}
T  \cong \left[ \begin{array}{cccc}
\zeta_1^{-1} & 0 & 0 & \cdots \\
0 & \zeta_2^{-1} & 0 & \cdots \\
0 & 0 & \zeta_3^{-1} & \cdots \\
\vdots & \vdots & \vdots & \ddots \end{array} \right],
\end{equation}
\begin{equation}
\label{se:e5}
I - zT  \cong \left[ \begin{array}{cccc}
(-1)\zeta_1^{-1}(z-\zeta_1) & 0 & 0 & \cdots \\
0 & (-1)\zeta_2^{-1}(z-\zeta_2) & 0 & \cdots \\
0 & 0 & (-1)\zeta_3^{-1}(z-\zeta_3) & \cdots \\
\vdots & \vdots & \vdots & \ddots \end{array} \right]
\end{equation}
for all $z \in {\mathbb C}$ and
\begin{equation}
\label{se:e6}
(I - zT)^{-1} \cong \left[ \begin{array}{cccc}
(-1)\zeta_1(z-\zeta_1)^{-1} & 0 & 0 & \cdots \\
0 & (-1)\zeta_2(z-\zeta_2)^{-1} & 0 & \cdots \\
0 & 0 & (-1)\zeta_3(z-\zeta_3)^{-1} & \cdots \\
\vdots & \vdots & \vdots & \ddots \end{array} \right]
\end{equation}
for all $z \in {\mathbb C} \setminus \sigma$.  The projections are defined by
\begin{equation}
\label{se:e7}
P_1 \cong \left[ \begin{array}{cccc}
1 & 0 & 0 & \cdots \\
0 & 0 & 0 & \cdots \\
0 & 0 & 0 & \cdots \\
\vdots & \vdots & \vdots & \ddots \end{array} \right], \hspace{3mm} P_2 \cong \left[ \begin{array}{cccc}
0 & 0 & 0 & \cdots \\
0 & 1 & 0 & \cdots \\
0 & 0 & 0 & \cdots \\
\vdots & \vdots & \vdots & \ddots \end{array} \right], \hspace{3mm} P_3 \cong \left[ \begin{array}{cccc}
0 & 0 & 0 & \cdots \\
0 & 0 & 0 & \cdots \\
0 & 0 & 1 & \cdots \\
\vdots & \vdots & \vdots & \ddots \end{array} \right], \ldots
\end{equation}
and so on.  We note in particular that $\{ \bff_n \}_{n \in {\mathbb N}}$ is complete in the space $S$ and so ${\mathfrak P} = \sum_{\mbox{\bf \scriptsize s}, n \in {\mathbb N}} P_n = I$.  Thus $P_\infty = I - {\mathfrak P} = \bigzero$.  Consequently $R_\infty(z) \equiv \bigzero$.  Hence, in this case, the remnant resolvent is trivial.  For each $n \in {\mathbb N}$ the Laurent series representation at $z = \zeta_n$ is given by
\begin{align}
\label{se:e8}
\lefteqn{ (I - z T)^{-1}} \nonumber \\
& = (-1)\zeta_n(z-\zeta_n)^{-1} P_n + \mbox{$\sum_{\mbox{\bf \scriptsize s}, m \in {\mathbb N}, m \neq n}$} (-1)\zeta_m(z-\zeta_m)^{-1} P_m \nonumber \\
& = (-1)\zeta_n(z-\zeta_n)^{-1} P_n + \mbox{$\sum_{\mbox{\bf \scriptsize s}, m \in {\mathbb N}, m \neq n}$} \left[ \mbox{$\sum_{k \in -1+ {\mathbb N}}$}\, \zeta_m(\zeta_m - \zeta_n)^{-k-1}(z - \zeta_n)^k \right]\! P_m
\end{align}
for $z \in {\mathcal D}_{\zeta_n,(0,r_n)}$ where $r_n = \min_{m \neq n} \lvert \zeta_m - \zeta_n \rvert$ and where we have used the Taylor series expansion
\begin{align*}
(z - \zeta_m)^{-1} & = (-1)(\zeta_m - \zeta_n)^{-1}[ 1 - (\zeta_m - \zeta_n)^{-1}(z - \zeta_n)]^{-1} \\
& = (-1) \mbox{$\sum_{k \in -1+{\mathbb N}}$} (\zeta_m - \zeta_n)^{-k-1}(z - \zeta_n)^k 
\end{align*}
for $z \in {\mathcal D}_{\zeta_n, [0, r_n)}$ and all $m \neq n$.  The global representation 
is given by
\begin{equation}
\label{se:e9}
(I - zT)^{-1} = (-1) \mbox{$\sum_{\mbox{\bf \scriptsize s}, n \in {\mathbb N}}$}\, \zeta_n (z - \zeta_n)^{-1}P_n
\end{equation}
for $z \in {\mathbb C} \setminus \sigma$.  For each $n \in {\mathbb N}$ the projected time series $\bfx_n \sim \{ x_{n,t} \bff_n \}_{t \in {\mathbb Z}}$ satisfies the projected equation of motion
\begin{equation}
\label{se:e10}
x_{n,t}\bff_n - x_{n,t-1}T\bff_n = \varepsilon_{n,t}\bff_n 
\end{equation}
for each $t \in {\mathbb Z}$ where $\bveps_n \sim \{ \varepsilon_{n,t} \bff_n \}_{t \in {\mathbb Z}}$ denotes the known projected innovation series.  We know that $T \bff_n = \zeta_n^{-1} \bff_n$ and so the components $x_{n,t}$ and $\varepsilon_{n,t}$ satisfy the natural forward recursion
\begin{equation}
\label{se:e11}
x_{n,t} = \varepsilon_{n,t} + \zeta_n^{-1} x_{n,t-1} 
\end{equation}
for all $t \in {\mathbb Z}$.  If $x_{n,t_0}$ is known and $t \in t_0 + {\mathbb N}$ then we can work our way upstream using repeated application of the recursion to show that after $t - t_0$ steps {we can see that}
\begin{equation}
\label{se:e12}
x_{n,t} =  \mbox{$\sum_{\ell=0}^{t-t_0-1}$} (\zeta_n^{-1})^\ell \varepsilon_{n,t-\ell} + (\zeta_n^{-1})^{t-t_0} x_{n,t_0}
\end{equation}
is uniquely determined by the observed value.  If we apply the recursion for $t+r$ steps where $t+r \in {\mathbb N}$ we obtain the more general formula
\begin{equation}
\label{se:e13}
x_{n,t} = \mbox{$\sum_{\ell=0}^{t+r-1}$} (\zeta_n^{-1})^\ell \varepsilon_{n,t-\ell} + (\zeta_n^{-1})^{t+r} x_{n,-r}.
\end{equation}
If $\bveps$ is subexponential the inequality $\lvert \zeta_n^{-1} \rvert < 1$ ensures that $\sum_{\ell=0}^{t+r-1} (\zeta_n^{-1})^\ell \varepsilon_{n,t-\ell}$ converges absolutely as $r \to \infty$.  Therefore
\begin{equation}
\label{se:e14}
x_{n,t} = \mbox{$\sum_{\ell \in -1+{\mathbb N}}$}\, (\zeta_n^{-1})^\ell \varepsilon_{n,t-\ell} + (\zeta_n^{-1})^{t-t_0} c_{n,t_0,-\infty} = \zeta_n \bnab_n^{-1} \varepsilon_{n,t} + (\zeta_n^{-1})^{t-t_0} c_{n,t_0,-\infty} 
\end{equation}
for each $n \in {\mathbb N}$ and all $t \in t_0-1+{\mathbb N}$ where $c_{n,t_0,-\infty} = \lim_{r \to \infty} (\zeta_n^{-1})^r\, x_{n,t_0-r} \in {\mathbb C}$.  In fact this formula provides a valid uniquely defined solution for all $t \in {\mathbb Z}$ because $\zeta_n^{-1}$ is nonzero for all $n \in {\mathbb N}$.  The particular formula (\ref{se:e14}) is a much simplified case of the general formula (\ref{mr:e13}) because $R_{n,-1} = -\zeta_nP_n$ and $R_{n,-k} = 0$ for all $k \in 1 + {\mathbb N}$.  Thus $R(z)$ has a simple pole at $z = \zeta_n$ for each $n \in {\mathbb N}$.   Each subspace $X_n$ is one dimensional and so each time series component is simply a complex number and the solution for each component is a sequence of complex numbers.} $\hfill \Box$
\end{example}

\section{An example where the remnant spectral subspace is infinite dimensional}
\label{s:erssid}

We consider an example where $A_0 = I$ is the identity operator and $A_1$ is a compact operator with an infinite dimensional kernel.

\begin{example}
\label{ex:4}
\rm{Let $S = L^2([-1,1])$ where $L^2([-1,1])$ denotes the set of complex-valued square integrable functions on the interval $[-1,1]$.  The inner product on $S$ is defined by 
\begin{equation*}
\langle \bfx, \bfy \rangle = \mbox{$\int_{-1}^1$} \bfx(u) \overline{\bfy}(u) du
\end{equation*}
for each $\bfx, \bfy \in S$ where $\overline{\bfy}$ denotes the conjugate function.  Define an orthonormal basis $\{ \bff_n \}_{n \in -1+{\mathbb N}}$ by setting
\begin{equation*}
\bff_0(u) = 2^{-1/2}, \  \bff_{2m-1}(u) = \sin\> m \pi u \  \mbox{ for all }m \in {\mathbb N}, \  \bff_{2m}(u) = \cos\> m\pi u \  \mbox{ for all }m \in {\mathbb N},
\end{equation*}
and all $u \in [-1,1]$.  Choose a fixed real number $r \in (0,1)$ and define the operator $T \in {\mathcal B}(S)$ given by
\begin{equation*}
T \bfx = \mbox{$\sum_{m \in {\mathbb N}}$}\, r^m \langle \bfx, \bff_{2m-1} \rangle \bff_{2m-1}.
\end{equation*}
We have $T \bff_0 = \bfzero$, $T \bff_{2m-1} = r^m \bff_{2m-1}$ for all $m \in {\mathbb N}$ and $T \bff_{2m} = \bfzero$ for all $m \in {\mathbb N}$.  The function $T\bfx$ lies in the subspace $\overline{\text{span}}(\{ f_{2m-1} \}_{m \in {\mathbb N}})$ defined by the odd numbered basis vectors.  The operator $T$ is compact and $\ker (T) = \overline{\text{span}}(\{ f_{2m} \}_{m \in -1+{\mathbb N}})$ is the subspace spanned by the even numbered basis vectors.

Now let $X = Y = S$ and set $A_0 = I \in {\mathcal B}(S)$ and $A_1 = -T \in {\mathcal B}(S)$.  The spectral points are $\zeta_m = r^{-m}$ for each $m \in {\mathbb N}$ and $\zeta_\infty = \infty$ and the corresponding spectral spaces are the one dimensional spaces $S_m = \text{span}(f_{2m-1})$ defined by each individual odd numbered basis vector and the infinite dimensional subspace $S_\infty = \ker(T) = \overline{\text{span}}(\{ f_{2m} \}_{m \in -1+{\mathbb N}})$ defined by the set of all even numbered basis vectors.  Once again the simplest way to explain the details is to represent the time series $\bfx_t$ and the innovation series $\bveps_t$ as Fourier series for each $t \in {\mathbb Z}$.  Thus we write
\begin{equation}
\label{erssid:e1}
\bfx_t(u) \sim \mbox{$\sum_{n \in -1+{\mathbb N}}$}\, x_{n,t} \bff_n(u) \quad \mbox{and} \quad \bveps_t(u) \sim \mbox{$\sum_{n \in -1+{\mathbb N}}$}\, \varepsilon_{n,t} \bff_n(u)
\end{equation}
where $x_{n,t} = \int_{-1}^1 \bfx_t(u)\bff_n(u)du \in {\mathbb C}$ and $\varepsilon_{n,t} = \int_{-1}^1 \bveps_t(u)\bff_n(u)du \in {\mathbb C}$ for each $n \in -1+{\mathbb N}$.  In terms of the subspaces $S_m$ for each $m \in {\mathbb N}$ and $S_\infty$ and their respective bases $\{ \bff_{2m-1} \}$ for each $m \in {\mathbb N}$ and $\{ \bff_{2m} \}_{m \in -1+{\mathbb N}}$ we have the infinite matrix representations
\begin{equation}
\label{erssid:e2}
I \cong \left[ \begin{array}{cccc|c}
1 & 0 & 0 & \cdots & \bfzero^T \\
0 & 1 & 0 & \cdots & \bfzero^T \\
0 & 0 & 1 & \cdots & \bfzero^T \\
\vdots & \vdots & \vdots & \ddots & \vdots \\ \hline
\bfzero & \bfzero & \bfzero & \cdots & I_\infty \end{array} \right] \quad \mbox{and} \quad 
T \cong \left[ \begin{array}{cccc|c}
\zeta_1^{-1} & 0 & 0 & \cdots & \bfzero^T \\
0 & \zeta_2^{-1} & 0 & \cdots & \bfzero^T \\
0 & 0 & \zeta_3^{-1} & \cdots & \bfzero^T \\
\vdots & \vdots & \vdots & \ddots & \vdots \\ \hline
\bfzero & \bfzero & \bfzero & \cdots & \bigzero_\infty \end{array} \right]
\end{equation}
with characteristic pencil
\begin{equation}
\label{erssid:e3}
I - zT \cong \left[ \begin{array}{cccc|c}
1 - \zeta_1^{-1}z & 0 & 0 & \cdots & \bfzero^T \\
0 & 1-\zeta_2^{-1}z & 0 & \cdots & \bfzero^T \\
0 & 0 & 1-\zeta_3^{-1}z & \cdots & \bfzero^T \\
\vdots & \vdots & \vdots & \ddots & \vdots \\ \hline
\bfzero & \bfzero & \bfzero & \cdots & I_\infty \end{array} \right]
\end{equation}
and resolvent
\begin{equation}
\label{erssid:e4}
(I - zT)^{-1} \cong \left[ \begin{array}{cccc|c}
(-1)\zeta_1(z - \zeta_1)^{-1} & 0 & 0 & \cdots & \bfzero^T \\
0 & (-1)\zeta_2(z - \zeta_2)^{-1}  & 0 & \cdots & \bfzero^T \\
0 & 0 & (-1)\zeta_3(z - \zeta_3)^{-1} & \cdots & \bfzero^T \\
\vdots & \vdots & \vdots & \ddots & \vdots \\ \hline
\bfzero & \bfzero & \bfzero & \cdots & I_\infty \end{array} \right]
\end{equation}
where the inverse is well defined for $z \notin \{ \zeta_m \}_{m \in {\mathbb N}_\infty}$.  The residual resolvent is
\begin{equation}
\label{erssid:e5}
R_\infty(z) = P_\infty \cong \left[ \begin{array}{cccc|c}
0 & 0 & 0 & \cdots & \bfzero^T \\
0 & 0 & 0 & \cdots & \bfzero^T \\
0 & 0 & 0 & \cdots & \bfzero^T \\
\vdots & \vdots & \vdots & \ddots & \vdots \\ \hline
\bfzero & \bfzero & \bfzero & \cdots & I_\infty \end{array} \right].
\end{equation}
The projected time series $\bfx_{2m-1} = \{ \bfx_{2m-1,t} \}_{t \in {\mathbb Z}} \sim \{ x_{2m-1,t} \bff_{2m-1} \}_{t \in {\mathbb Z}} \in S_m^{\mathbb Z}$ satisfies the projected equation of motion
\begin{equation}
\label{erssid:e6}
x_{2m-1,t} \bff_{2m-1} - T \left( x_{2m-1,t-1}\bff_{2m-1} \right) = \varepsilon_{2m-1,t} \bff_{2m-1} 
\end{equation}
for each $t \in {\mathbb Z}$ where $\bveps_{2m-1} = \{ \bveps_{2m-1,t} \}_{t \in {\mathbb Z}} \sim \{ \varepsilon_{2m-1,t} \bff_{2m-1} \}_{t \in {\mathbb Z}} \in S_m^{\mathbb Z}$ is the projected innovation series.  We know that $T\bff_{2m-1} = \zeta_m^{-1} \bff_{2m-1}$ for each $m \in {\mathbb N}$.  Therefore this equation becomes
\begin{equation}
\label{erssid:e7}
x_{2m-1,t} \bff_{2m-1} - \zeta_m^{-1} x_{2m-1,t-1}\bff_{2m-1} = \varepsilon_{2m-1,t} \bff_{2m-1} 
\end{equation}
which we can rewrite in the form of a forward recursion
\begin{equation}
\label{erssid:e8}
\bfx_{2m-1,t} = \bveps_{2m-1,t} + \zeta_m^{-1} \bfx_{2m-1,t-1}
\end{equation}
for all $t \in {\mathbb Z}$.  Let $t_0 = 0$ be the initial time.  Repeated application of the recursion gives
\begin{align}
\label{erssid:e9}
\bfx_{2m-1,t} & = \mbox{$\sum_{\ell \in -1 + {\mathbb N}}$}\, \zeta_m^{-\ell} \bveps_{2m-1,t-\ell} + \zeta_m^{-t}\bfc_{2m-1,0,-\infty}  \nonumber \\
& = \zeta_m \bnab_m^{-1} \bveps_{2m-1,t} + \zeta_m^{-t} \bfc_{2m-1,0,-\infty}
\end{align}
for all $t \in {\mathbb Z}$ where $\bfc_{2m-1,0,-\infty} = \lim_{r \to \infty} \zeta_m^{-r}\bfx_{2m-1,-r}$.  The projected time series
\begin{equation*}
\bfx_\infty = \{ \bfx_{\infty,t} \}_{t \in {\mathbb Z}} \sim \{ \mbox{$\sum_{m \in -1 + {\mathbb N}}$} x_{2m,t} \bff_{2m} \}_{t \in {\mathbb Z}}
\end{equation*}
satisfies the projected equation of motion
\begin{equation}
\label{erssid:e10}
\mbox{$\sum_{m \in -1 + {\mathbb N}}$} x_{2m,t} \bff_{2m} - T \left( \mbox{$\sum_{m \in -1 + {\mathbb N}}$} x_{2m,t-1}\bff_{2m} \right) = \mbox{$\sum_{m \in -1 + {\mathbb N}}$} \varepsilon_{2m,t} \bff_{2m} 
\end{equation}
for each $t \in {\mathbb Z}$ where $\bveps_\infty = \{ \bveps_{\infty,t} \}_{t \in {\mathbb Z}} \sim \{ \sum_{m \in -1 + {\mathbb N}} \varepsilon_{2m,t} \bff_{2m} \}_{t \in {\mathbb Z}}$ denotes the projected innovation series.  We know that $T\bff_{2m} = \bfzero$ for each $m \in -1 + {\mathbb N}$.  Therefore
\begin{equation}
\label{erssid:e11}
\mbox{$\sum_{m \in -1+{\mathbb N}}$} x_{2m,t} \bff_{2m} = \mbox{$\sum_{m \in -1+{\mathbb N}}$} \varepsilon_{2m,t} \bff_{2m} 
\end{equation}
for all $t \in {\mathbb Z}$.  Thus we have the elementary solution
\begin{equation}
\label{erssid:e12}
\bfx_{\infty,t} = \bveps_{\infty,t}
\end{equation}
for all $t \in {\mathbb Z}$.} $\hfill \Box$
\end{example} 

\section*{Funding}

This research did not receive any specific grant from funding agencies in the public, commercial, or not-for-profit sectors.

\section*{Declaration of generative AI and AI-assisted technologies in the manuscript preparation process}

We used ChatGPT (OpenAI) to help check the mathematical arguments, suggest improvements to the reasoning and exposition, and format the manuscript and references for submission. We take full responsibility for the final content of the article.

\end{document}